\documentclass[11pt]{amsart}
\usepackage{amsmath,amssymb,amsthm,mathtools,hyperref,booktabs,longtable,array}
\usepackage{tikz}
\newtheorem{theorem}{Theorem}[section]
\newtheorem{lemma}[theorem]{Lemma}
\newtheorem{proposition}[theorem]{Proposition}
\newtheorem{corollary}[theorem]{Corollary}
\theoremstyle{definition}
\theoremstyle{remark}
\newcommand{\Oo}{\mathcal{O}}
\newcommand{\ZZ}{\mathbb{Z}}\newcommand{\QQ}{\mathbb{Q}}\newcommand{\RR}{\mathbb{R}}

\newcommand{\hull}{\mathcal H}           %
\newcommand{\pt}{\mathfrak p_2}          %
\newcommand{\hEuc}{\textup{(Euc)}}
\newcommand{\hQuad}{\textup{(Quad)}}
\newcommand{\hNeg}{\textup{(Neg)}}
\newcommand{\hSq}{\textup{(Sq)}}
\title[{Reflective lattices over $\ZZ[\sqrt3]$}]{Reflective hyperbolic lattices of rank $3$ over $\ZZ[\sqrt3]$: Mark's method without a unit of norm $-1$}
\author{John Mcleod}
\address{Solvo.ai}
\email{john@solvo.ai}
\date{\today}
\begin{document}
\sloppy %
\begin{abstract}
We classify the strongly squarefree reflective hyperbolic lattices of rank~$3$ over
$\ZZ[\sqrt3]$, extending the method of \cite{McLeodGeneral} to a ring without a unit of
norm $-1$. Up to isometry and scaling by totally positive units there are exactly $89$ classes, $55$
positive definite and $34$ negative definite at the second real place, and $178$ classes up
to isometry. Every lattice with a corner of angle $\pi/4$ is similar to
$\langle-d,1,1\rangle$ or to $P\oplus\langle-d\rangle$ for one explicit unimodular binary
lattice $P$, and no lattice has a corner of angle $\pi/6$. The classification is
computer-assisted, with an exact certificate for every candidate; the certificates are
re-checked by an independent program. The Lean kernel checks the reflectivity certificates
and the identifications within classes, but not the completeness of the list.
\end{abstract}
\maketitle
\section{Introduction}\label{sec:intro}

This paper is a sequel to \cite{McLeodGeneral}, which adapts Mark's method \cite{Mark2018}
to norm-Euclidean real quadratic orders with a unit of norm $-1$ and classifies the strongly
squarefree (SSF) reflective hyperbolic lattices of rank~$3$ over $\ZZ[\varphi]$ and
$\ZZ[\frac{1+\sqrt{13}}2]$. We refer to \cite{McLeodGeneral} for the background and the
literature, and treat $\ZZ[\sqrt3]$, for which we found no classification.

$\QQ(\sqrt3)$ is the norm-Euclidean real quadratic field of smallest discriminant whose
fundamental unit $\varepsilon=2+\sqrt3$ has norm $+1$. Then $\varepsilon$ is totally
positive but not a square, and the narrow class number is $2$. Both $2$ and $3$ ramify, and
neither prime above them has a totally positive generator (Proposition~\ref{prop:zsqrt3}). Section~\ref{sec:changes} goes
through each statement of \cite{McLeodGeneral} that uses a unit of norm $-1$ and gives the
version without it. The changes are governed by the narrow class group: two families of
lattices, by their sign at the second real place; good factorisations with mixed signs; a
unit condition that now removes configurations; two classes of root norms per narrowly
principal divisor; and classes up to the similarity $L\sim\varepsilon L$.

\paragraph{Results.} Up to isometry and scaling there are exactly $89$ classes of SSF
reflective hyperbolic lattices of rank~$3$ over $\ZZ[\sqrt3]$, and $178$ up to isometry
(Theorem~\ref{thm:main3}, which states the counted objects precisely). The theorem is
computer-assisted: each of the $1584$ candidates is decided by an exact certificate, and
the certificates are re-checked by an independent program. The Lean kernel checks the
reflectivity certificates of the $89$ representatives and the $747$ identifications within
classes. All ten arithmetic triangle groups with invariant trace field $\QQ(\sqrt3)$ are
realised.

Over $\ZZ[\varphi]$ every SSF lattice with a corner of angle $\pi/4$ is a diagonal form
$\langle-d,1,1\rangle$ \cite[Prop.~8.1]{McLeodGeneral}. Over $\ZZ[\sqrt3]$ this fails, but
Allcock's analysis of $B_2$ corners still determines the lattice
(Theorem~\ref{thm:B2sqrt3}): a corner whose two root norms have ratio $2$ forces
$L\sim\langle-d,1,1\rangle$, and a corner with ratio $\varepsilon$ forces
$L\sim P\oplus\langle-d\rangle$ with
$P=\begin{psmallmatrix}1+\sqrt3&1\\1&\sqrt3-1\end{psmallmatrix}$ unimodular. Of the $29$
classes with a $\pi/4$ corner, $19$ are of the first kind and $10$ of the second. No SSF
lattice over $\ZZ[\sqrt3]$ has a corner of angle $\pi/6$ (Proposition~\ref{prop:G2sqrt3}),
because $3$ ramifies; over the rings of \cite{McLeodGeneral} such corners occur.

\paragraph{Conventions.}\label{sec:setting} We use the notation, definitions and hypotheses
\hEuc, \hQuad, \hNeg{} and \hSq{} of \cite[\S2]{McLeodGeneral}, and cite its statements by
number; in particular $x\gg0$ means that $x$ is totally positive, $U^2$ is the group of
squares of units, and $\gamma(m)=4\cos^2(\pi/m)$. \cite[\S2.4]{McLeodGeneral} lists the steps that use \hNeg; Section~\ref{sec:changes}
replaces each of them, and every other result of \cite[Part~1]{McLeodGeneral} holds under
\hEuc{} and \hQuad{} and is used unchanged. A root of a lattice that is negative definite at
$\sigma$ is a root of an admissible multiple of it (Section~\ref{sec:ch-normalform}). Without
\hNeg{} the field profile \cite[\S2.5]{McLeodGeneral} also contains an element $f$ with
$f>0>\sigma(f)$ (Section~\ref{sec:canonical}).
\section{Arithmetic of \texorpdfstring{$\ZZ[\sqrt3]$}{Z[sqrt3]}}\label{sec:arithmetic}

Let $\Oo=\ZZ[\sqrt3]$, with profile $(c_0,c_1)=(3,0)$ and fundamental unit
$\varepsilon=2+\sqrt3$. We write $\pi_2=1+\sqrt3$, $\pt=(\pi_2)$ and
$\mathfrak p_3=(\sqrt3)$.

\begin{proposition}\label{prop:zsqrt3}
\begin{enumerate}
\item $\Oo$ is norm-Euclidean, so \hEuc{} and \hQuad{} hold.
\item $N(\varepsilon)=1$ and no element of $\Oo$ has norm $-1$. So \hNeg{} fails, every
  unit has norm $1$, $U^+=\langle\varepsilon\rangle$, $U^2=\langle\varepsilon^2\rangle$,
  and $[U^+:U^2]=2$.
\item $\pi_2^2=2\varepsilon$ and $\sqrt3^{\,2}=3$, so $2$ and $3$ ramify. Every generator of
  $\pt$ or $\mathfrak p_3$ has negative norm, so neither is narrowly principal.
\item An odd prime $p\ne3$ splits if $p\equiv\pm1\bmod12$ and is inert otherwise; the primes
  above $p$ are narrowly principal if $p\equiv1\bmod12$, and not if $p\equiv11\bmod12$; an
  inert $(p)$ is narrowly principal.
\item $\gamma(m)\in\Oo$ exactly for $m\in\{2,3,4,6,12\}$, with
  $\gamma(m)=0,1,2,3,\varepsilon$.
\end{enumerate}
\end{proposition}
\begin{proof}
(1) $\QQ(\sqrt3)$ is norm-Euclidean \cite{ChatlandDavenport1950}, and rounding coordinates
is a Euclidean division \cite[Remark~2.2]{McLeodGeneral}.
(2) $N(2+\sqrt3)=1$, and $x^2-3y^2\equiv x^2\not\equiv-1\bmod3$. (3) Direct computation; the generators are $u\pi_2$ and $u\sqrt3$ with $N(u)=1$, of
norms $-2$ and $-3$, while a totally positive element has positive norm.
(4) The splitting is quadratic reciprocity \cite[\S5.1]{Cohen1993}. A generator of a prime
above a split $p$ has norm $\pm p$, and $x^2-3y^2=\pm p$ forces $\pm p\equiv x^2\bmod3$. An
inert $p$ is itself a totally positive generator.
(5) For $m\ge3$, $\gamma(m)=2+2\cos(2\pi/m)$ generates $\QQ(\cos2\pi/m)$, which is
$\QQ(\sqrt5)$ for $m=5,10$ and $\QQ(\sqrt2)$ for $m=8$; and $\gamma(12)=2+\sqrt3$. The list
of $m$ is that of \cite[Lemma~4.1]{McLeodGeneral}.
\end{proof}

The implementation derives $\{2,3,4,6,12\}$ from the profile, and checks \hEuc, \hQuad,
the fundamentality of $\varepsilon$ and whether \hNeg{} holds before any computation
\cite[\S A.7]{McLeodGeneral}.
\section{The method without a unit of norm \texorpdfstring{$-1$}{-1}}\label{sec:changes}

Throughout this section $\Oo=\ZZ[\theta]$ satisfies \hEuc{} and \hQuad{} but not \hNeg. Then
the fundamental unit $\varepsilon>1$ has norm $1$, every unit $\pm\varepsilon^k$ has norm
$1$, $U^+=\langle\varepsilon\rangle$ and $U^2=\langle\varepsilon^2\rangle$. We give, in the
order of the pipeline, the statements of \cite{McLeodGeneral} that use \hNeg{} \cite[\S2.4]{McLeodGeneral} in the form that holds without \hNeg. Once they are replaced, no
step of the method needs \hNeg. Table~\ref{tab:changes} summarises the changes.

\subsection{Generators and the narrow class group}\label{sec:canonical}
By \hEuc{} every nonzero fractional ideal $\mathfrak a$ is principal, and its generators
$g>0$ form one orbit of $U^+$. Since $\varepsilon/\sigma(\varepsilon)=\varepsilon^2$,
exactly one of them satisfies $1\le|g/\sigma(g)|<\varepsilon^2$: the \emph{canonical
generator} of $\mathfrak a$. As every unit has norm $1$, all generators $g>0$ of
$\mathfrak a$ have the same sign at $\sigma$, and $\mathfrak a$ is \emph{narrowly
principal}, that is, has a totally positive generator, if and only if this sign is $+$.

\begin{lemma}\label{lem:narrow}
The narrowly principal ideals have index $2$ in the group of fractional ideals, and
$f=\sqrt D$, where $K=\QQ(\sqrt D)$ with $D$ squarefree, satisfies $f>0>\sigma(f)$, so $(f)$
is not narrowly principal.
\end{lemma}
This is the standard fact that the narrow class number is twice the class number when
there is no unit of norm $-1$ \cite[\S5.2]{Cohen1993}: the sign at $\sigma$ of a positive
generator is a well-defined homomorphism to $\{\pm1\}$, and $\sqrt D\in\Oo$ (if
$\Oo=\ZZ[\frac{1+\sqrt D}2]$, then $\sqrt D=2\theta-1$) shows that it is onto. We fix such an $f$; over $\ZZ[\sqrt3]$, $f=\sqrt3$.

A totally positive element is determined modulo unit squares by its ideal \emph{and one
bit}: the totally positive generators of a narrowly principal ideal are the
$\varepsilon^kg$, which form two classes, $g$ and $\varepsilon g$, modulo $U^2$. So two
normalisations that coincide under \hNeg{} must be kept apart: the canonical generator,
modulo $U^+$, used for ideals; and a representative modulo $U^2$ (window $\varepsilon^4$),
used for root norms.

\subsection{The normal form and the two families}\label{sec:ch-normalform}
Under \hNeg{} a hyperbolic lattice that is negative definite at $\sigma$ becomes admissible
after scaling by a unit, so every similarity class has a primitive admissible
representative \cite[\S2.5]{McLeodGeneral}. Without \hNeg{} this fails.

\begin{lemma}[normal form]\label{lem:normalform}
Let $L$ be a primitive hyperbolic lattice that is negative definite at $\sigma$. Then no unit
multiple of $L$ is admissible, and $fL$ is admissible with content $(f)$. Conversely, if $M$
is admissible with content $\mathfrak c$ and canonical generator $g$ of $\mathfrak c$, then
$M/g$ is primitive, and positive definite at $\sigma$ if and only if $\mathfrak c$ is
narrowly principal.
\end{lemma}
\begin{proof}
If $cL$ is admissible then $c>0>\sigma(c)$, and a unit with these signs has norm $-1$. The
rest follows from the definitions and Section~\ref{sec:canonical}.
\end{proof}

So every similarity class of primitive SSF hyperbolic lattices contains a primitive lattice
of exactly one of two kinds: \emph{admissible}, or \emph{$\sigma$-negative}, that is,
negative definite at $\sigma$. The pipeline works with the admissible lattices $L$ and $fL$.
Over $\ZZ[\sqrt3]$:
\begin{itemize}
\item an admissible primitive $L$ has $\det L<0<\sigma(\det L)$, so $N(\det L)<0$ and
  $(\det L)$ is not narrowly principal; in particular $\det L$ is not a unit;
\item a $\sigma$-negative $L$ has $\det L$ negative at both places, so $(\det L)$ is
  narrowly principal, and $\det L$ may be a unit. Exactly one of the $34$ $\sigma$-negative
  classes is unimodular: \#4$^*$ of Appendix~\ref{sec:list3}, which is
  $P\oplus\langle-1\rangle$ with $P$ as in Theorem~\ref{thm:B2sqrt3}.
\end{itemize}
Both families come from the same run: a configuration Gram matrix that is negative definite
at $\sigma$ is multiplied by $f$ (Section~\ref{sec:ch-configurations}), and every later step
is invariant under scaling.

\subsection{Good factorisations and corners}\label{sec:ch-factorisations}

\begin{lemma}[good factorisations without \hNeg]\label{lem:goodfact}
Let $a,b$ be roots of an admissible lattice with $\mu=-\hat a\cdot\hat b>0$, and let
$u,v$ be as in \cite[Lemma~4.2]{McLeodGeneral}. Then $u,v>0$ and $\sigma(u)\sigma(v)>0$;
$u$ and $v$ are totally positive if $(u)$ is narrowly principal and both have sign $(+,-)$
otherwise. Replacing $b$ by $\alpha b$, $\alpha\in U^+$, replaces $(u,v)$ by
$(u/\alpha,\alpha v)$, and the pairs modulo this action correspond to the ideal
factorisations $(u)(v)=(4\mu^2)$.
\end{lemma}
\begin{proof}
Everything except the signs is \cite[Lemma~4.2]{McLeodGeneral}, whose proof does not use
\hNeg{} once $U^2$ is replaced by $U^+$. As $uv=4\mu^2$ and $a^2,b^2\gg0$,
$\sigma(u)\sigma(v)>0$, and the sign of $\sigma(u)$ is that of every positive generator of
$(u)$ (Section~\ref{sec:canonical}).
\end{proof}
Under \hNeg, $b$ can be replaced by $\varepsilon b$ with $\sigma(\varepsilon)<0$, which
makes $u,v\gg0$; here that is impossible when $(u)$ is not narrowly principal. The
statement on norm ratios \cite[Cor.~4.3]{McLeodGeneral} still holds, since $U^+$ changes
$u/v$ by $\alpha^{-2}\in U^2$. Over $\ZZ[\sqrt3]$ the factorisations of $(\gamma(m))$ and
the norm ratios at a corner of angle $\pi/m$, modulo unit squares, are:
\begin{center}
\begin{tabular}{c|c|l}
$m$ & $(\gamma(m))$ & $(u,v)$ and ratio $u/v$\\\hline
$3$ & $(1)$ & $(1,1)$: $1$\\
$4$ & $\pt^2$ & $(1,2)$: $\frac12$;\quad $(\pi_2,\sqrt3-1)$: $\varepsilon$;\quad $(2,1)$: $2$\\
$6$ & $\mathfrak p_3^2$ & $(1,3)$: $\frac13$;\quad $(\sqrt3,\sqrt3)$: $1$;\quad $(3,1)$: $3$\\
$12$ & $(1)$ & $(1,\varepsilon)$: $\varepsilon^{-1}\equiv\varepsilon$
\end{tabular}
\end{center}
The middle factorisations at $\pi/4$ and $\pi/6$ have sign $(+,-)$ and exist only because
$\pt$ and $\mathfrak p_3$ are not narrowly principal. At $\pi/4$ the middle ratio is
$\pi_2/(\sqrt3-1)=\varepsilon$, a totally positive unit that is not a square. Over
$\ZZ[\varphi]$, where $2$ is inert, the ratio at $\pi/4$ is always $2$ or $\frac12$
\cite[Cor.~4.3]{McLeodGeneral}.

\subsection{Configurations: the square-unit condition}\label{sec:ch-configurations}
For a configuration with roots $r,t,r'$, take the good factorisations $(A,B)$, $(A',B')$,
$(C,C')$ of \cite[\S5.2]{McLeodGeneral}, one per ideal factorisation, with canonical
generators. As there, $w=AB'C'/(A'BC)$ is a totally positive unit; but now it need not be a
square.

\begin{lemma}[square-unit condition]\label{lem:squareunit}
For the types SE$_1$, SP$_1$ and CP, a configuration with given ideal factorisations exists
if and only if $w\in U^2$ and the Gram matrix of \cite[Lemmas~5.3--5.5]{McLeodGeneral}, with
$\eta^2=w$, is hyperbolic; it is then unique up to unit multiples of its roots. If its Gram
matrix is negative definite at $\sigma$, it is multiplied by $f$.
\end{lemma}
\begin{proof}
For actual roots, with $A,\dots,C'$ computed from them, $w=1$. By
\cite[Remark~5.2]{McLeodGeneral}, rescaling the roots by units leaves $w$ unchanged and
changing the representatives of the three factorisations, now by elements of $U^+$, to
$(A/\alpha_1,\alpha_1B)$, $(A'/\alpha_2,\alpha_2B')$ and $(C/\alpha_3,\alpha_3C')$, multiplies
$w$ by $(\alpha_2\alpha_3/\alpha_1)^2\in U^2$. So the class of $w$ in
$U^+/U^2$ is an invariant of the factorisations, and it is trivial when the configuration
exists. The rest is as in \cite[Remark~5.2]{McLeodGeneral}.
\end{proof}
So configurations of these types with $w\in\varepsilon U^2$ do not exist, and the
implementation discards them. A configuration Gram matrix is negative definite at $\sigma$
exactly when $(A)$ is not narrowly principal: its root norms have the sign of the lattice at
$\sigma$, and $r^2=2A$ \cite[Lemmas~5.3--5.5]{McLeodGeneral}, with $A$ a canonical generator
(Section~\ref{sec:canonical}). Over $\ZZ[\sqrt3]$ the admissible corner values now include
$\gamma(12)=\varepsilon$, and there are $229$, $1396$, $4739$, $93060$ and $110459$
configurations of types SE$_1$, SE$_0$, SP$_1$, SP$_0$ and CP.

\subsection{Root norms}\label{sec:ch-rootnorms}

\begin{lemma}[classes of root norms]\label{lem:rootnormclasses}
Let $L$ be admissible. The totally positive divisors of $2\det L$, modulo unit squares, are
the classes of $n$ and $\varepsilon n$, for $(n)$ running over the narrowly principal ideal
divisors of $2\det L$, with $n$ the canonical generator. The two classes of each pair are
distinct, and every root norm lies in one of them.
\end{lemma}
\begin{proof}
The totally positive generators of a narrowly principal $(n)$ are the $\varepsilon^kn$,
which form two classes modulo $U^2=\langle\varepsilon^2\rangle$; other ideals have none.
Every root norm is totally positive and divides $2\det L$ \cite[Lemma~3.1]{McLeodGeneral}.
\end{proof}
So the enumeration of mirrors near a point \cite[Lemma~7.1]{McLeodGeneral} runs over two
norms for each narrowly principal divisor of $2\det L$ and none for the others; the rest of
its proof is unchanged. Under \hNeg{} there is one class per ideal divisor.

\subsection{Candidates}\label{sec:ch-ramified}
The construction of candidates \cite[\S6]{McLeodGeneral} uses only \hEuc{} and works at
every prime, split, inert or ramified. Each candidate $M$ is divided by the canonical
generator $g$ of its content, and the SSF test is applied to $M/g$; it is recorded as $M/g$
if the content is narrowly principal and as $fM/g$ otherwise (Lemma~\ref{lem:normalform}).
The enumeration of $\mathfrak p$-primary submodules was tested against Birkhoff's formula
\cite{Birkhoff1935,Butler1994} on all module types that occur over $\ZZ[\sqrt3]$, as over the
other fields \cite[\S A.7]{McLeodGeneral}.

\subsection{Classes up to similarity}\label{sec:ch-classes}

\begin{lemma}[scaling]\label{lem:scaling}
Let $L$ and $cL$, with $c\in K^\times$, both be primitive, SSF and hyperbolic with
hyperbolic place $\mathrm{id}$. Then $c\in U^+$, so $c\in\{1,\varepsilon\}$ modulo $U^2$,
and $cL\cong L$ if $c\in U^2$. If $L$ has odd rank $n$, then $L$ and $\varepsilon L$ are not
isometric.
\end{lemma}
\begin{proof}
The first two statements are the argument of \cite[\S2.5]{McLeodGeneral}: $c$ is a unit
since both lattices are primitive, and $c>0$ since both have signature $(2,1)$ at
$\mathrm{id}$; a positive unit has norm $1$, so $c\in U^+$. An isometry $T\in GL_n(\Oo)$
from $L$ to $\varepsilon L$ would give $\varepsilon^n(\det T)^2=1$, so $\varepsilon^n$ would
be the square of a unit $\pm\varepsilon^k$, which is impossible for odd $n$ as every unit is
$\pm\varepsilon^k$.
\end{proof}
In even rank the determinant does not separate $L$ from $\varepsilon L$, and the last
statement may fail. In rank~$3$, therefore, each similarity class consists of exactly
two isometry classes, $L$ and $\varepsilon L$, and they are told apart by $\det L$ modulo
$U^2$. An identification of a candidate with its class representative is now a
$T\in GL_3(\Oo)$ with $T^{\mathsf T}(cG_{\mathrm{rep}})T=G$, $c\in\{1,\varepsilon\}$. The
chamber invariant $\iota$ \cite[Lemma~7.6]{McLeodGeneral} records ideals, which do not
change under $L\mapsto\varepsilon L$; so reflective lattices with different invariants are
not even similar. Of the $747$ identifications within classes over $\ZZ[\sqrt3]$, $436$
are isometries and $311$ are similarities by $\varepsilon$.

\begin{table}[ht]
\centering\small
\caption{What changes without \hNeg, and over $\ZZ[\sqrt3]$.}\label{tab:changes}
\begin{tabular}{>{\raggedright\arraybackslash}p{2.6cm}>{\raggedright\arraybackslash}p{8.6cm}}
\toprule
step & change\\
\midrule
generators & canonical generator modulo $U^+$ and root norms modulo $U^2$ differ (\S\ref{sec:canonical})\\
normal form & two families; $\sigma$-negative lattices are handled as $fL$ (Lemma~\ref{lem:normalform})\\
good factorisations & one per ideal factorisation, of sign $(+,-)$ if not narrowly principal (Lemma~\ref{lem:goodfact})\\
configurations & $w$ must lie in $U^2$ (Lemma~\ref{lem:squareunit})\\
root norms & two classes $n,\varepsilon n$ per narrowly principal divisor (Lemma~\ref{lem:rootnormclasses})\\
classes & up to $L\sim\varepsilon L$; $L\not\cong\varepsilon L$ (Lemma~\ref{lem:scaling})\\
corners of angle $\pi/4$ & two normal forms instead of one (Theorem~\ref{thm:B2sqrt3})\\
Lean window & ratio $\varepsilon^4\approx194$, against $\varphi^4\approx6.85$ over $\ZZ[\varphi]$ (Section~\ref{sec:verification})\\
\bottomrule
\end{tabular}
\end{table}
\section{Corners of angle \texorpdfstring{$\pi/4$ and $\pi/6$}{pi/4 and pi/6}}\label{sec:corners}

Over $\ZZ[\varphi]$, where $2$ is inert, a corner of angle $\pi/4$ forces
$L\cong\langle-d,1,1\rangle$ \cite[Prop.~8.1]{McLeodGeneral}, following Allcock's analysis
of $B_2$ corners \cite[Table~1]{Allcock2012Mem}. Over $\ZZ[\sqrt3]$ the prime above $2$
ramifies and is not narrowly principal, and the norm ratio at a $\pi/4$ corner can be
$\varepsilon$ (Section~\ref{sec:ch-factorisations}). The same analysis still determines the
lattice, but there are two normal forms. Let
\[
P=\begin{pmatrix}1+\sqrt3&1\\1&\sqrt3-1\end{pmatrix},\qquad\det P=1 .
\]
$P$ is positive definite at $\mathrm{id}$ and negative definite at $\sigma$, so for $d\gg0$
the lattice $P\oplus\langle-d\rangle$ is hyperbolic and $\sigma$-negative.

\begin{theorem}\label{thm:B2sqrt3}
Let $L$ be a primitive SSF hyperbolic lattice of rank~$3$ over $\ZZ[\sqrt3]$, let $r,s$ be
the simple roots at a corner of angle $\pi/4$ of a chamber of $W(L)$, and let $z$ generate
the orthogonal complement of $r,s$ in $L$. Then $L=(\Oo r+\Oo s)\oplus\Oo z$, and:
\begin{enumerate}
\item[(a)] if $r^2/s^2\in2U^2\cup\frac12U^2$, then $L$ is admissible and $L$ is isometric
  to $\langle-d,1,1\rangle$ or to $\varepsilon\langle-d,1,1\rangle$ for some $d\in\Oo$ with
  $d>0>\sigma(d)$;
\item[(b)] if $r^2/s^2\in\varepsilon U^2$, then $L$ is $\sigma$-negative and $L$ is
  isometric to $P\oplus\langle-d\rangle$ or to $\varepsilon(P\oplus\langle-d\rangle)$ for some
  $d\gg0$.
\end{enumerate}
In particular all corners of angle $\pi/4$ of $L$ are of the same kind, which is determined
by the sign of $L$ at $\sigma$. Conversely, if $\langle-d,1,1\rangle$ is admissible and SSF,
it has a corner of kind (a) at $e_1$, and if $P\oplus\langle-d\rangle$ is SSF, it has a
corner of kind (b) at $e_3$.
\end{theorem}

\begin{proof}
Let $\delta_\sigma\in\{\pm1\}$ be the sign of $L$ at $\sigma$ ($+1$ if $L$ is admissible, $-1$ if
it is $\sigma$-negative). Every root norm is positive
and has sign $\delta_\sigma$ at $\sigma$, since the roots of $L$ are those of an admissible
multiple $cL$ with $\sigma(c)$ of sign $\delta_\sigma$ (Section~\ref{sec:ch-normalform}). By
Section~\ref{sec:ch-factorisations} the ratio $r^2/s^2$ lies in $2U^2$, $\frac12U^2$ or
$\varepsilon U^2$ (up to exchanging $r$ and $s$, which we do freely). Let
$\Lambda=\Oo r+\Oo s$, let $E=L\cap K\Lambda$ and $F=L\cap Kz=\Oo z$, and let
$\hull=\{x\in K\Lambda:2(x\cdot r)/r^2,\ 2(x\cdot s)/s^2\in\Oo\}$ be the reflective hull of
$\{r,s\}$. Since $E$ and $F$ are saturated and orthogonal complements of each other, the
projections of $L$ give isomorphisms of $\Gamma=L/(E\oplus F)$ with a submodule of $E^\#/E$
and with a submodule of $F^\#/F\cong\Oo/(z^2)$, which is cyclic; and
$\det E\cdot\det F=\det L\cdot\mathfrak g^2$, with $\mathfrak g$ the order ideal of
$\Gamma$. As $r,s$ are roots, the projection of $L$ to $K\Lambda$ lies in $\hull$. Roots are
primitive, so $r/\pi_2,s/\pi_2\notin L$. Write $v$ for the valuation at $\pt$, and recall
$\pi_2^2=2\varepsilon$ and $2/\pi_2=\sqrt3-1\in\Oo$.

We use one estimate twice. Suppose $x=y+\lambda+\gamma z\in L$ with $y\in\hull$,
$\lambda\in E$, $\gamma\in K$, $\pi_2y\in E$ and $y\notin E$. Then
$\pi_2\gamma z=\pi_2x-\pi_2y-\pi_2\lambda\in F$, so $\pi_2\gamma\in\Oo$, and $\gamma\notin\Oo$,
since otherwise $y=x-\lambda-\gamma z\in L\cap K\Lambda=E$. So $v(\gamma)=-1$. If moreover
$(y+\lambda)^2\in\Oo$, then $x^2\in\Oo$ forces $\gamma^2z^2\in\Oo$, that is,
$v(z^2)\ge2$. $(\ast)$

\emph{Case (a).} Rescaling $s$ by a unit, $r^2=a$, $s^2=2a$ and $r\cdot s=-a$ with $a\in\Oo$,
and a direct computation gives $\hull=\Lambda+\Oo\frac s2$, so $\hull/\Lambda\cong\Oo/\pt^2$,
whose only nonzero proper submodule is generated by $\frac{\pi_2}2s=\varepsilon s/\pi_2$. A
nonzero $E/\Lambda$ would contain $\varepsilon s/\pi_2$, and then $s/\pi_2\in L$; so
$E=\Lambda$. Suppose
$\Gamma\ne0$. Its image in $\hull/E=\hull/\Lambda\cong\Oo/\pt^2$ is a nonzero submodule, and
every nonzero submodule of $\Oo/\pt^2$ contains $\pt/\pt^2$; so $L$ contains some
$x=\varepsilon s/\pi_2+\lambda+\gamma z$; from
$x\cdot r\in\Oo$ we get $\pi_2\mid a$, and $(\varepsilon s/\pi_2+\lambda)^2\in\Oo$, so
$v(z^2)\ge2$ by $(\ast)$. If $\mathfrak g=\pt$, then $v(\det L)=2v(a)+v(z^2)-2\ge2$. If
$\mathfrak g=\pt^2$, then $L$ also contains some $s/2+\lambda'+\gamma'z$, whose product
with $r$ gives $2\mid a$, and $v(\det L)\ge4+2-4=2$. Both contradict SSF, so $\Gamma=0$,
$L=\Lambda\oplus\Oo z$ and $\det L=a^2z^2$. As $\det L$ is squarefree, $a$ is a unit; it has
norm $1$, so $\sigma(a)>0$, $\delta_\sigma=+1$, and $a\in\{1,\varepsilon\}U^2$. After a
further unit rescaling, $a\in\{1,\varepsilon\}$, and $r,r+s$ is an orthogonal basis of
$\Lambda$, since $r\cdot(r+s)=a-a=0$, with $r^2=(r+s)^2=a$. So $L\cong\langle z^2,a,a\rangle$, which is
$\langle-d,1,1\rangle$ with $d=-z^2$ if $a=1$, and $\varepsilon\langle-d,1,1\rangle$ with
$d=-\varepsilon^{-1}z^2$ if $a=\varepsilon$.

\emph{Case (b).} Rescaling $s$ by a unit, $r^2=\varepsilon s^2$. Put $c=-r\cdot s\in\Oo$. From
$c^2=r^2s^2/2$ and $(\sqrt3-1)^2=2/\varepsilon$ we get $s^2=c(\sqrt3-1)$ and $r^2=c\pi_2$, so
the Gram matrix of $(r,s)$ is $c\Lambda_0$ with
$\Lambda_0=\begin{psmallmatrix}\pi_2&-1\\-1&\sqrt3-1\end{psmallmatrix}\cong P$ (replace $s$
by $-s$), $\det\Lambda_0=1$, and $\sigma(c)$ has the sign $-\delta_\sigma$. Solving the two
conditions defining $\hull$ gives $\hull=\pi_2^{-1}\Lambda$, so
$\hull/\Lambda\cong(\Oo/\pt)^2$, with nonzero classes $r/\pi_2$, $s/\pi_2$ and
$h=(r+s)/\pi_2$. As $E$ contains neither of the first two, $E=\Lambda$ or $E=\Lambda+\Oo h$.

\emph{(b1) $E=\Lambda$.} $\Gamma$ is killed by $\pt$ and embeds in a cyclic module, so
$\mathfrak g\in\{(1),\pt\}$. Suppose $\mathfrak g=\pt$, and let $x=y+\lambda+\gamma z\in L$
with $y\in\{r/\pi_2,s/\pi_2,h\}$. The products $x\cdot s$, $x\cdot r$, $x\cdot r$
respectively equal $-c/\pi_2$, $-c/\pi_2$, $c\sqrt3/\pi_2$ modulo $\Oo$, and $\sqrt3$ is
prime to $\pt$, so $\pi_2\mid c$. Then $(y+\lambda)^2\in\Oo$, since $y^2$ is $c/\pi_2$,
$c/(\varepsilon\pi_2)$ or $c(\sqrt3-1)/\varepsilon$, and $2y\cdot\lambda\in(2/\pi_2)\Oo$. By
$(\ast)$, $v(z^2)\ge2$, and $v(\det L)=2v(c)+v(z^2)-2\ge2$, which contradicts SSF. So
$L=c\Lambda_0\oplus\Oo z$ and $\det L=c^2z^2$. Hence $c$ is a unit, $\sigma(c)>0$,
$\delta_\sigma=-1$, and, as in case (a), $L\cong\Lambda_0\oplus\langle z^2\rangle$ or
$L\cong\varepsilon(\Lambda_0\oplus\langle\varepsilon^{-1}z^2\rangle)$.

\emph{(b2) $E=\Lambda+\Oo h$.} Then $h\cdot r=c\sqrt3/\pi_2\in\Oo$, so $c=\pi_2u$ with
$u\in\Oo$, and in the basis $(r,h)$ the Gram matrix of $E$ is $uE_0$ with
$E_0=\begin{psmallmatrix}2\varepsilon&\sqrt3\\\sqrt3&2\varepsilon^{-1}\end{psmallmatrix}$,
$\det E_0=1$. Now $\hull/E\cong\Oo/\pt$ is generated by $r/\pi_2$. If $\Gamma\ne0$, some
$x=r/\pi_2+\lambda+\gamma z$ lies in $L$; $x\cdot h\in\Oo$ gives $\pi_2\mid u$,
$(r/\pi_2+\lambda)^2\in\Oo$ gives $v(z^2)\ge2$ by $(\ast)$, and
$v(\det L)=2v(u)+v(z^2)-2\ge2$, a contradiction. So $L=E\oplus\Oo z$ and $u$ is a unit. Since
$E_0$ is unimodular and its values lie in $2\Oo$, every $t\in E$ with $t^2\in2uU$ is
primitive and satisfies $2(t\cdot x)/t^2\in\Oo$ for all $x\in L$, so it is a root. One such
vector is
\[
t=(2\sqrt3-3)r-h=\tfrac{3\sqrt3-5}2\,r-\tfrac{\sqrt3-1}2\,s,\qquad t^2=2u\varepsilon^{-1}.
\]
Its coefficients have opposite signs. The mirror of a vector $\alpha r+\beta s$ meets the open
sector $\{x\cdot r<0,\,x\cdot s<0\}$ in the tangent plane at the vertex $r^\perp\cap s^\perp$
if and only if $\alpha\beta<0$ (at $\mathrm{id}$), since $x\mapsto(x\cdot r,x\cdot s)$ maps
that plane onto $\RR^2$. So the mirror of $t$ passes through the interior of the sector, and $r$ and $s$ are not the walls of a chamber at this
vertex: case (b2) does not occur. (As $c=\pi_2u$ with $u$ a unit has $\sigma(c)<0$, (b2)
could only have occurred for admissible $L$.)

\emph{Converse.} At $e_1$ of $\langle-d,1,1\rangle$, and at $e_3$ of
$P\oplus\langle-d\rangle$, the roots orthogonal to the vertex are the primitive vectors $t$
of the binary lattice $B=\langle1,1\rangle$, resp.\ $B=P$, with $t^2\mid2$ and $t^2$ of the
sign of the root norms, since $B$ is unimodular. By a direct check, up to units they are
$\pm e_2,\pm e_3,\pm(e_2\pm e_3)$, resp.\ $\pm e_1$, $\pm e_2$, $\pm(e_1-\pi_2e_2)$,
$\pm((\sqrt3-1)e_1-e_2)$: four mirrors through the vertex, so the chamber has a corner of
angle $\pi/4$ there, with norm ratio $2$, resp.\ $\varepsilon$.
\end{proof}

The \emph{direct check} in the converse is finite: a root $t$ of $B$ has $t^2$ in a finite
set of classes modulo unit squares, and after multiplying $t$ by a unit, $t^2$ and
$\sigma(t^2)$ are both bounded, so the coordinates of $t$ lie in a finite box at both
places.

\begin{corollary}\label{cor:B2sqrt3}
Of the $89$ classes of Theorem~\ref{thm:main3}, exactly $29$ have a corner of angle $\pi/4$:
$19$ admissible classes similar to some $\langle-d,1,1\rangle$, and $10$ $\sigma$-negative
classes similar to some $P\oplus\langle-d\rangle$ (marked $\dagger$ and $\ddagger$ in
Appendix~\ref{sec:list3}).
\end{corollary}
\begin{proof}
Theorem~\ref{thm:B2sqrt3}, applied to the chambers of the representatives.
\end{proof}
As a check, the conclusion was verified directly at every $\pi/4$ corner of these chambers, in exact
arithmetic: $(r,s,z)$ is a basis of $L$ with Gram matrix
$c\begin{psmallmatrix}1&-1\\-1&2\end{psmallmatrix}\oplus\langle z^2\rangle$ in kind (a) and
$c\Lambda_0\oplus\langle z^2\rangle$ in kind (b), $c\in\{1,\varepsilon\}$; and the $19$ classes of kind (a) are exactly the classes found by the
diagonal check of Section~\ref{sec:results-diagonal}.

\begin{proposition}\label{prop:G2sqrt3}
No primitive SSF hyperbolic lattice of rank~$3$ over $\ZZ[\sqrt3]$ has a chamber corner of
angle $\pi/6$.
\end{proposition}
\begin{proof}
Let $r,s$ be the simple roots at a corner of angle $\pi/6$, so that $4(r\cdot s)^2=3r^2s^2$
and $r\cdot s<0$. By Section~\ref{sec:ch-factorisations} the ratio $r^2/s^2$ lies in $U^2$,
$3U^2$ or $\frac13U^2$; exchanging $r$ and $s$ and rescaling $s$ by a unit positive at
$\mathrm{id}$, $r^2=s^2$ or $r^2=3s^2$.

If $r^2=s^2$, then $r\cdot s=-\frac{\sqrt3}2r^2\in\Oo$, and as $\sqrt3$ is prime to $2$,
$r^2=2m$ with $m\in\Oo$ and $r\cdot s=-\sqrt3m$. Let $t=r-s$. Then $t^2=(4+2\sqrt3)m=2\varepsilon
m$, and for $x\in L$ both $x\cdot r$ and $x\cdot s$ lie in $m\Oo$, since $r,s$ are roots; so
$2(t\cdot x)/t^2\in\varepsilon^{-1}\Oo=\Oo$ and the reflection in $t$ preserves $L$. As
$t^2>0$ at $\mathrm{id}$, it is a reflection of $W(L)$, and its mirror cuts the sector at
the corner, as in case (b2) above, since the coefficients of $t$ have opposite signs. This
case needs neither SSF nor rank~$3$.

If $r^2=3s^2$, then $r\cdot s=-\frac32s^2\in\Oo$, so $s^2=2b$, $r^2=6b$, $r\cdot s=-3b$
with $b\in\Oo$. Solving $2(y\cdot r)/r^2,\ 2(y\cdot s)/s^2\in\Oo$ for $y=\alpha r+\beta s$
gives $2\alpha-\beta,\ 2\beta-3\alpha\in\Oo$, hence $\alpha,\beta\in\Oo$: the reflective hull
of $\{r,s\}$ is $\Lambda=\Oo r+\Oo s$ itself. As in the proof of
Theorem~\ref{thm:B2sqrt3}, the projection of $L$ to $K\Lambda$ lies in the hull, so
$L=\Lambda\oplus\Oo z$ and $\det L=\det\Lambda\cdot z^2=3b^2z^2$. Since $3=\sqrt3^{\,2}$, the
prime $\mathfrak p_3$ divides $\det L$ twice, and $L$ is not SSF.
\end{proof}
So, over $\ZZ[\sqrt3]$, the only angles of the chambers are $\pi/2$, $\pi/3$, $\pi/4$ and
$\pi/12$, as in Appendix~\ref{sec:list3}. The second case is where $\ZZ[\sqrt3]$ differs from
the rings of \cite{McLeodGeneral}: there $3$ is inert or split, $3b^2z^2$ can be squarefree,
and corners of angle $\pi/6$ occur ($10$, $16$ and $8$ classes over $\ZZ[\sqrt2]$,
$\ZZ[\varphi]$ and $\ZZ[\frac{1+\sqrt{13}}2]$); the first case needs $3$ to ramify. The
proposition was not used in the computation, which found no corner of angle $\pi/6$ on its
own: it is an independent check of the enumeration.
\section{Results}\label{sec:results}

By Lemma~\ref{lem:scaling}, scaling by a positive $c\in K$ relates two primitive lattices
with hyperbolic place $\mathrm{id}$ only if $c\in U^+$; so the sign at $\sigma$ of a
primitive lattice is an invariant of its similarity class. Lattices whose hyperbolic place
is $\sigma$, the Galois conjugates of those counted below, are not counted
\cite[\S2.2]{McLeodGeneral}.

\begin{theorem}[computer-assisted]\label{thm:main3}
Consider the primitive SSF hyperbolic lattices $L$ of rank~$3$ over $\ZZ[\sqrt3]$ with
hyperbolic place $\mathrm{id}$, of either sign at $\sigma$, that are reflective.
\begin{enumerate}
\item Up to isometry and scaling by $U^+$ there are exactly $89$ of them: $55$ admissible
  and $34$ $\sigma$-negative. They are listed in Appendix~\ref{sec:list3}. A $\sigma$-negative
  lattice is counted as itself, not as $fL$, and lattices with hyperbolic place $\sigma$ (the
  Galois conjugates of these) are not counted.
\item Up to isometry there are exactly $178$: each class in (1) consists of the two
  isometry classes of $L$ and $\varepsilon L$.
\end{enumerate}
The lattice stage produces $1584$ locally simple SSF candidates, $50$, $205$, $108$, $795$
and $426$ from configurations of types SE$_1$, SE$_0$, SP$_1$, SP$_0$ and CP; $836$ are
certified reflective and $748$ non-reflective. The number of classes with $k$ sides is:
\begin{center}\setlength{\tabcolsep}{4pt}
\begin{tabular}{l|cccccccccccccc}
sides & 3&4&5&6&7&8&9&10&11&12&14&16&18&20\\ \hline
classes & 2&11&6&12&6&13&2&13&1&6&8&7&1&1\\
of which $\sigma$-negative & 0&3&2&8&2&5&1&5&1&1&4&2&0&0
\end{tabular}
\end{center}
\end{theorem}
\begin{proof}[On the proof]
By Lemma~\ref{lem:normalform} and Allcock's theorem \cite{Allcock2012Mem} (in the form
\cite[Thm.~5.1]{McLeodGeneral}), every
lattice counted in (1) is similar to a candidate, $L$ or $fL$. The reflective candidates
are grouped into $89$ classes by explicit identifications, isometries or similarities by
$\varepsilon$, and the representatives have pairwise different chamber invariants, so the
classes are pairwise not similar (Section~\ref{sec:ch-classes}). (2) follows from (1) and
Lemma~\ref{lem:scaling}.
\end{proof}

The status of each part of the proof is as over $\ZZ[\varphi]$
\cite[\S11, Table~1]{McLeodGeneral}: the reflectivity certificates and the identifications
are checked by the Lean kernel (Section~\ref{sec:verification}), and the other parts in exact
arithmetic, by the implementation and by an independent program.

\subsection{Triangles}\label{sec:results-triangles}
Takeuchi's list \cite{Takeuchi1977} contains ten arithmetic triangle groups with invariant
trace field $\QQ(\sqrt3)$: $(2,3,12)$, $(2,4,12)$, $(2,6,12)$, $(2,12,12)$, $(3,3,6)$,
$(3,4,12)$, $(3,12,12)$, $(4,4,6)$, $(6,6,6)$, $(6,12,12)$. Only two of them are chambers
of SSF reflective lattices: two classes have triangular chambers, $(2,3,12)$ and $(2,4,12)$.
The other eight occur as short-edge configurations whose triangle is subdivided by the
mirrors of the lattice: for every short-edge configuration that is a triangle and every SSF
lattice $M$ in which its roots are roots, the chamber of $W(M)$ in the triangle was computed,
certified and matched to one of the $89$ classes ($26$ lattices in all). The other eight triangles are tiled by chambers of one of these two classes:
$(2,6,12)$, $(3,3,6)$, $(3,4,12)$, $(3,12,12)$ and $(6,6,6)$ by $(2,3,12)$, and
$(2,12,12)$, $(4,4,6)$ and $(6,12,12)$ by $(2,4,12)$. Each containment is one of Singerman's
inclusions of triangle groups \cite{Singerman1972}, and the two groups are Takeuchi's
commensurability classes IV and~V \cite{Takeuchi1977b}, as tabulated in
\cite[Table App~1]{NaganoShiga2016}.

\subsection{Diagonal forms}\label{sec:results-diagonal}
By Theorem~\ref{thm:B2sqrt3}, the reflective admissible $\langle-d,1,1\rangle$ are exactly
the members of the $19$ classes of kind (a), up to the similarity by $\varepsilon$. As a
check independent of the classification, we decided all $104$ SSF admissible
$\langle-d,1,1\rangle$ with $|N(d)|\le200$, taking $d$ modulo unit squares (so $d$ and
$\varepsilon d$ are both run). Exactly $22$ are reflective, and they fall into the $19$
classes of kind (a), three pairs $\{d,\varepsilon d\}$ giving the same class (\#3:
$d=\pm1+\sqrt3$; \#40: $3+5\sqrt3$, $-9+7\sqrt3$; \#41: $-3+5\sqrt3$, $9+7\sqrt3$); the other $82$
are certified non-reflective. The largest $|N(d)|$ among the reflective ones is $147$, for
$d=-21+14\sqrt3$. AlVin \cite{Guglielmetti2017,AlVinRepo} (commit \texttt{d92006a}, which supports
diagonal forms over $\QQ(\sqrt3)$ through the option \texttt{-k=Q[sqrt 3]}), run on all
$104$ forms, never contradicts this. On none of the $82$ non-reflective
forms did it terminate within $60$ s; non-termination is expected there, since AlVin
terminates only when it has found a polygon of finite area, which would make the lattice
reflective. Within a limit of one hour per form it terminates
for $16$ of the $22$ reflective ones, each time with our simple roots up to units and a
cocompact chamber of finite covolume according to CoxIter \cite{CoxIter2015}; for the other six, every root
it prints is a root of our chamber.

\paragraph{Known lattices.} Two of the classes are known to be reflective
\cite[\S6.8.3]{Guglielmetti2017}: \#1, as
$\langle-(3+2\sqrt3),1,1\rangle\cong\langle-(-3+2\sqrt3),1,1\rangle$ (the two values of
$d$ differ by the unit square $\varepsilon^2$), and \#5, as $\langle-\sqrt3,1,1\rangle$. The
arithmetic triangle groups of Section~\ref{sec:results-triangles} are known as groups
\cite{Takeuchi1977}.
\section{Verification}\label{sec:verification}

\subsection{Formal verification}
The formal development, the statement proved for each class, the certificate format and the
trusted base are those of \cite[\S\S A.1--A.2]{McLeodGeneral}, with $\Oo$ modelled as
$\ZZ[x]/(x^2-3)$. The kernel checks the certificates of all $89$ classes and all $747$
identifications; for a similarity by $\varepsilon$ the checked statement is $T^{\mathsf T}(\varepsilon
G_{\mathrm{rep}})T=G$. Proposition~\ref{prop:zsqrt3}(1)--(3) are proved in Lean (the module
\texttt{Ring/ZSqrt3}; the names are in the code repository). The formal verification covers
the reflectivity of the $89$ classes and the identifications, not the completeness of the
list: that every SSF reflective lattice is similar to one of the $1584$ candidates, that the
other $748$ are non-reflective and that the $89$ classes are pairwise not similar rest on the
implementation and on the independent program of Section~\ref{sec:indep}.

One point is specific to $\ZZ[\sqrt3]$. The certificate of a $\sigma$-negative class is for
the admissible lattice $fL$ ($34$ of the $89$), so its root norms are totally positive. It lists the candidate root norms in a
window $\sigma(m)\le m<\frac pq\sigma(m)$, which must contain a fundamental domain for unit
squares: multiplying a root by $\varepsilon$ multiplies $m/\sigma(m)$ by
$\varepsilon^2/\sigma(\varepsilon)^2=\varepsilon^4=97+56\sqrt3\approx193.99$, and the
certificates use $p/q=195$ (over $\ZZ[\varphi]$, $\varphi^4\approx6.85$ and $p/q=7$). This
window is checked independently of the implementation's two norm classes per divisor
(Lemma~\ref{lem:rootnormclasses}), so the reflectivity certificates do not depend on that
lemma being implemented correctly. The vertex coordinates in the certificates have up to $14$
digits (up to $8$ over $\ZZ[\varphi]$); the $89$ certificates take $28$\,MB of Lean source
($68$\,MB for the $144$ over $\ZZ[\varphi]$).

What is not formalised is as over $\ZZ[\varphi]$ \cite[Table~1]{McLeodGeneral}, together with
Proposition~\ref{prop:zsqrt3}(4)--(5) and the bookkeeping of Section~\ref{sec:changes}.

\subsection{Independent re-check}\label{sec:indep}
Every certificate over $\ZZ[\sqrt3]$ was checked a second time by the independent PARI/GP
program of \cite[\S A.3]{McLeodGeneral} \cite{PARI2}. Over $\ZZ[\sqrt3]$ it differs in two points, both written from
the statements of this paper: its root norms are the two classes $n$ and $\varepsilon n$ for
each narrowly principal divisor of $2\det L$, computed with PARI's own ideal factorisation
and narrow class test (Lemma~\ref{lem:rootnormclasses}); and an identification may be a
similarity by a totally positive unit. It enumerates the roots near each certificate by its
own exact Fincke--Pohst search, so a norm class missing from the implementation would make
its check of the translation and chamber certificates fail. It reads the candidates, with their Gram matrices and certificates, from the
implementation's output, and re-checks each certificate, each identification, the chamber
invariants and that every reflective candidate lies in a class; it does not regenerate the
configurations or the candidates, whose completeness rests on
\cite[Lemmas~5.6 and~6.1]{McLeodGeneral}, Section~\ref{sec:changes} and the implementation.
It passes every certificate: all $1584$ candidates ($836$ reflective,
$748$ non-reflective), the $89$ classes and the $747$ identifications within classes, and every
reflective candidate lies in one of the $89$ classes. After the change the checker was re-run on
the three rings of \cite{McLeodGeneral}, with the same results as before.

\subsection{Further checks}
\begin{itemize}
\item The diagonal forms (Section~\ref{sec:results-diagonal}) and the triangle groups
  (Section~\ref{sec:results-triangles}) were decided independently of the classification and
  agree with it.
\item The implementation was changed to remove \hNeg{} before this field was run. After the
  change the test suite still passed over $\ZZ[\sqrt2]$ and $\ZZ[\varphi]$, including Mark's
  configuration counts \cite[Table~1]{Mark2018}, and over $\ZZ[\omega]$ a rerun of the lattice
  stage reproduced every configuration and candidate record of the earlier run. These
  regression tests cover only the branch with \hNeg; the branch without it has no regression
  test against an independently known result, and is checked only by the independent program
  above and by the checks of Section~\ref{sec:results}.
\end{itemize}
\section{Open questions}\label{sec:open}

\begin{enumerate}
\item \emph{Other fields without \hNeg.} The other norm-Euclidean real quadratic fields
  without a unit of norm $-1$ are $\QQ(\sqrt D)$ for $D\in\{6,7,11,19,21,33,57\}$. The
  method needs only that $\Oo$ is a PID with a computable Euclidean division, so these
  fields need a division routine other than rounding and the field-specific facts of
  Section~\ref{sec:arithmetic}; they were not run.
\item \emph{Commensurability.} We do not determine the commensurability classes of the $89$
  reflection groups, beyond the containments of the triangle groups
  (Section~\ref{sec:results-triangles}).
\end{enumerate}
 
\appendix
\section{The list over \texorpdfstring{$\ZZ[\sqrt3]$}{Z[sqrt3]}}\label{sec:list3}

The $89$ classes of Theorem~\ref{thm:main3}, in the format of \cite[\S A.4]{McLeodGeneral},
with these differences. For each class we print one primitive member $L$, the one whose Gram matrix (in the
supplementary data) has the smallest entries; the angles, the root norms of its chamber and
the determinant are those of $L$. The other isometry class in the class, $\varepsilon L$, has
root norms $\varepsilon r_i^2$ and determinant $\varepsilon^3\det L\equiv\varepsilon\det L$
modulo unit squares. A star marks
the $\sigma$-negative classes; for them $L$ is negative definite at $\sigma$, and its root
norms have sign $(+,-)$. Norms and determinants are given modulo unit squares, each by the
representative $a+b\sqrt3$ with the smallest $|a|+|b|$; without \hNeg, $n$ and $\varepsilon n$ are
different classes. A dagger marks the classes similar to some $\langle-d,1,1\rangle$, a
double dagger those similar to some $P\oplus\langle-d\rangle$
(Corollary~\ref{cor:B2sqrt3}). Gram matrices and identifications are in the supplementary
data (Appendix~\ref{sec:code}).
{\footnotesize\setlength{\tabcolsep}{3pt}
\begin{longtable}{r>{\raggedright\arraybackslash}p{2.9cm}lc>{\raggedright\arraybackslash}p{5.2cm}}
\toprule
\# & angles $\pi/m_i$ & $\det$ & area$/\pi$ & norms $r_i^2$\\
\midrule\endhead
1 & (4,\allowbreak 2,\allowbreak 12) & $-3-2\sqrt3{}^\dagger$ & $\tfrac{1}{6}$ & ($2$,\allowbreak $1$,\allowbreak $4+2\sqrt3$)\\[1pt]
2 & (12,\allowbreak 2,\allowbreak 3) & $1-\sqrt3$ & $\tfrac{1}{12}$ & ($2$,\allowbreak $4+2\sqrt3$,\allowbreak $2$)\\[1pt]
3 & (4,\allowbreak 2,\allowbreak 4,\allowbreak 2) & $-1-\sqrt3{}^\dagger$ & $\tfrac{1}{2}$ & ($1$,\allowbreak $2$,\allowbreak $4+2\sqrt3$,\allowbreak $2+\sqrt3$)\\[1pt]
4$^*$ & (4,\allowbreak 2,\allowbreak 4,\allowbreak 2) & $-1{}^\ddagger$ & $\tfrac{1}{2}$ & ($1+\sqrt3$,\allowbreak $-1+\sqrt3$,\allowbreak $1+\sqrt3$,\allowbreak $-1+\sqrt3$)\\[1pt]
5 & (4,\allowbreak 2,\allowbreak 2,\allowbreak 2) & $-\sqrt3{}^\dagger$ & $\tfrac{1}{4}$ & ($2$,\allowbreak $1$,\allowbreak $3-\sqrt3$,\allowbreak $2+\sqrt3$)\\[1pt]
6$^*$ & (4,\allowbreak 2,\allowbreak 2,\allowbreak 2) & $-3+\sqrt3{}^\ddagger$ & $\tfrac{1}{4}$ & ($1+\sqrt3$,\allowbreak $-1+\sqrt3$,\allowbreak $6+4\sqrt3$,\allowbreak $1+\sqrt3$)\\[1pt]
7$^*$ & (3,\allowbreak 2,\allowbreak 2,\allowbreak 2) & $-3+\sqrt3$ & $\tfrac{1}{6}$ & ($2\sqrt3$,\allowbreak $2\sqrt3$,\allowbreak $-1+\sqrt3$,\allowbreak $1+\sqrt3$)\\[1pt]
8 & (3,\allowbreak 2,\allowbreak 2,\allowbreak 12) & $1-3\sqrt3$ & $\tfrac{7}{12}$ & ($2$,\allowbreak $2$,\allowbreak $8+2\sqrt3$,\allowbreak $4+2\sqrt3$)\\[1pt]
9 & (3,\allowbreak 2,\allowbreak 2,\allowbreak 12) & $7-5\sqrt3$ & $\tfrac{7}{12}$ & ($2$,\allowbreak $2$,\allowbreak $10+4\sqrt3$,\allowbreak $4+2\sqrt3$)\\[1pt]
10 & (12,\allowbreak 2,\allowbreak 2,\allowbreak 2) & $-9-7\sqrt3$ & $\tfrac{5}{12}$ & ($2$,\allowbreak $4+2\sqrt3$,\allowbreak $3-\sqrt3$,\allowbreak $5-\sqrt3$)\\[1pt]
11 & (2,\allowbreak 2,\allowbreak 12,\allowbreak 2) & $-3-5\sqrt3$ & $\tfrac{5}{12}$ & ($5+\sqrt3$,\allowbreak $3+\sqrt3$,\allowbreak $4+2\sqrt3$,\allowbreak $2$)\\[1pt]
12 & (3,\allowbreak 12,\allowbreak 2,\allowbreak 4) & $1-2\sqrt3{}^\dagger$ & $\tfrac{5}{6}$ & ($2$,\allowbreak $2$,\allowbreak $4+2\sqrt3$,\allowbreak $1$)\\[1pt]
13 & (12,\allowbreak 4,\allowbreak 2,\allowbreak 3) & $4-3\sqrt3{}^\dagger$ & $\tfrac{5}{6}$ & ($2$,\allowbreak $4+2\sqrt3$,\allowbreak $2+\sqrt3$,\allowbreak $2$)\\[1pt]
14$^*$ & (2,\allowbreak 2,\allowbreak 2,\allowbreak 2,\allowbreak 2) & $-3-\sqrt3$ & $\tfrac{1}{2}$ & ($-1+\sqrt3$,\allowbreak $3+2\sqrt3$,\allowbreak $1+\sqrt3$,\allowbreak $1+\sqrt3$,\allowbreak $2\sqrt3$)\\[1pt]
15 & (2,\allowbreak 2,\allowbreak 2,\allowbreak 2,\allowbreak 2) & $-\sqrt3$ & $\tfrac{1}{2}$ & ($1$,\allowbreak $2+\sqrt3$,\allowbreak $4+2\sqrt3$,\allowbreak $2+\sqrt3$,\allowbreak $3+\sqrt3$)\\[1pt]
16$^*$ & (2,\allowbreak 2,\allowbreak 2,\allowbreak 2,\allowbreak 2) & $-15-7\sqrt3$ & $\tfrac{1}{2}$ & ($-1+\sqrt3$,\allowbreak $6+8\sqrt3$,\allowbreak $1+\sqrt3$,\allowbreak $2\sqrt3$,\allowbreak $-1+3\sqrt3$)\\[1pt]
17 & (4,\allowbreak 2,\allowbreak 2,\allowbreak 2,\allowbreak 12) & $3-4\sqrt3{}^\dagger$ & $\tfrac{7}{6}$ & ($2$,\allowbreak $1$,\allowbreak $10+4\sqrt3$,\allowbreak $1$,\allowbreak $4+2\sqrt3$)\\[1pt]
18 & (2,\allowbreak 2,\allowbreak 2,\allowbreak 4,\allowbreak 12) & $6-5\sqrt3{}^\dagger$ & $\tfrac{7}{6}$ & ($2$,\allowbreak $2+\sqrt3$,\allowbreak $8+2\sqrt3$,\allowbreak $2+\sqrt3$,\allowbreak $4+2\sqrt3$)\\[1pt]
19 & (2,\allowbreak 2,\allowbreak 2,\allowbreak 2,\allowbreak 12) & $3-7\sqrt3$ & $\tfrac{11}{12}$ & ($2$,\allowbreak $11+5\sqrt3$,\allowbreak $3-\sqrt3$,\allowbreak $7-\sqrt3$,\allowbreak $4+2\sqrt3$)\\[1pt]
20$^*$ & (2,\allowbreak 2,\allowbreak 2,\allowbreak 2,\allowbreak 2,\allowbreak 2) & $-5-\sqrt3$ & $1$ & ($-1+\sqrt3$,\allowbreak $-2+4\sqrt3$,\allowbreak $1+\sqrt3$,\allowbreak $-1+\sqrt3$,\allowbreak $-2+4\sqrt3$,\allowbreak $1+\sqrt3$)\\[1pt]
21$^*$ & (2,\allowbreak 2,\allowbreak 2,\allowbreak 2,\allowbreak 2,\allowbreak 2) & $-9-\sqrt3$ & $1$ & ($-1+\sqrt3$,\allowbreak $-7+5\sqrt3$,\allowbreak $2\sqrt3$,\allowbreak $-1+\sqrt3$,\allowbreak $-7+5\sqrt3$,\allowbreak $2\sqrt3$)\\[1pt]
22$^*$ & (2,\allowbreak 2,\allowbreak 2,\allowbreak 2,\allowbreak 2,\allowbreak 2) & $-15+5\sqrt3$ & $1$ & ($-1+\sqrt3$,\allowbreak $30+20\sqrt3$,\allowbreak $1+\sqrt3$,\allowbreak $-5+5\sqrt3$,\allowbreak $2\sqrt3$,\allowbreak $5+5\sqrt3$)\\[1pt]
23$^*$ & (2,\allowbreak 2,\allowbreak 2,\allowbreak 2,\allowbreak 4,\allowbreak 2) & $-6+\sqrt3{}^\ddagger$ & $\tfrac{5}{4}$ & ($-1+2\sqrt3$,\allowbreak $\sqrt3$,\allowbreak $8+6\sqrt3$,\allowbreak $\sqrt3$,\allowbreak $1+\sqrt3$,\allowbreak $-1+\sqrt3$)\\[1pt]
24$^*$ & (2,\allowbreak 2,\allowbreak 2,\allowbreak 2,\allowbreak 2,\allowbreak 2) & $-3+\sqrt3$ & $1$ & ($2\sqrt3$,\allowbreak $1+\sqrt3$,\allowbreak $3+2\sqrt3$,\allowbreak $-1+\sqrt3$,\allowbreak $1+\sqrt3$,\allowbreak $-1+\sqrt3$)\\[1pt]
25 & (2,\allowbreak 2,\allowbreak 12,\allowbreak 2,\allowbreak 2,\allowbreak 12) & $15-11\sqrt3$ & $\tfrac{11}{6}$ & ($2$,\allowbreak $24+10\sqrt3$,\allowbreak $4+2\sqrt3$,\allowbreak $2$,\allowbreak $24+10\sqrt3$,\allowbreak $4+2\sqrt3$)\\[1pt]
26$^*$ & (2,\allowbreak 2,\allowbreak 2,\allowbreak 2,\allowbreak 4,\allowbreak 2) & $-9+4\sqrt3{}^\ddagger$ & $\tfrac{5}{4}$ & ($\sqrt3$,\allowbreak $1+2\sqrt3$,\allowbreak $6+4\sqrt3$,\allowbreak $1+2\sqrt3$,\allowbreak $1+\sqrt3$,\allowbreak $-1+\sqrt3$)\\[1pt]
27$^*$ & (2,\allowbreak 2,\allowbreak 2,\allowbreak 2,\allowbreak 2,\allowbreak 2) & $-5+\sqrt3$ & $1$ & ($-1+\sqrt3$,\allowbreak $-8+6\sqrt3$,\allowbreak $1+\sqrt3$,\allowbreak $-1+\sqrt3$,\allowbreak $-8+6\sqrt3$,\allowbreak $1+\sqrt3$)\\[1pt]
28 & (12,\allowbreak 2,\allowbreak 4,\allowbreak 2,\allowbreak 2,\allowbreak 3) & $-2-3\sqrt3{}^\dagger$ & $\tfrac{11}{6}$ & ($2$,\allowbreak $4+2\sqrt3$,\allowbreak $2+\sqrt3$,\allowbreak $4+2\sqrt3$,\allowbreak $2+\sqrt3$,\allowbreak $2$)\\[1pt]
29$^*$ & (2,\allowbreak 2,\allowbreak 2,\allowbreak 2,\allowbreak 2,\allowbreak 3) & $-9+\sqrt3$ & $\tfrac{7}{6}$ & ($2\sqrt3$,\allowbreak $-1+3\sqrt3$,\allowbreak $1+\sqrt3$,\allowbreak $6+8\sqrt3$,\allowbreak $-1+\sqrt3$,\allowbreak $2\sqrt3$)\\[1pt]
30 & (4,\allowbreak 2,\allowbreak 3,\allowbreak 2,\allowbreak 2,\allowbreak 12) & $-5-4\sqrt3{}^\dagger$ & $\tfrac{11}{6}$ & ($2$,\allowbreak $1$,\allowbreak $2$,\allowbreak $2$,\allowbreak $1$,\allowbreak $4+2\sqrt3$)\\[1pt]
31 & (12,\allowbreak 2,\allowbreak 3,\allowbreak 12,\allowbreak 2,\allowbreak 3) & $-5-5\sqrt3$ & $\tfrac{13}{6}$ & ($2$,\allowbreak $4+2\sqrt3$,\allowbreak $2$,\allowbreak $2$,\allowbreak $4+2\sqrt3$,\allowbreak $2$)\\[1pt]
32 & (2,\allowbreak 2,\allowbreak 2,\allowbreak 2,\allowbreak 2,\allowbreak 2,\allowbreak 4) & $-6-5\sqrt3{}^\dagger$ & $\tfrac{7}{4}$ & ($1$,\allowbreak $9+\sqrt3$,\allowbreak $2+\sqrt3$,\allowbreak $3+\sqrt3$,\allowbreak $5+2\sqrt3$,\allowbreak $2+\sqrt3$,\allowbreak $2$)\\[1pt]
33 & (2,\allowbreak 2,\allowbreak 2,\allowbreak 2,\allowbreak 2,\allowbreak 2,\allowbreak 2) & $-3-4\sqrt3$ & $\tfrac{3}{2}$ & ($2$,\allowbreak $5-2\sqrt3$,\allowbreak $2+\sqrt3$,\allowbreak $9-\sqrt3$,\allowbreak $1$,\allowbreak $3-\sqrt3$,\allowbreak $5-2\sqrt3$)\\[1pt]
34$^*$ & (2,\allowbreak 2,\allowbreak 2,\allowbreak 2,\allowbreak 2,\allowbreak 2,\allowbreak 2) & $-9-4\sqrt3$ & $\tfrac{3}{2}$ & ($2\sqrt3$,\allowbreak $8+6\sqrt3$,\allowbreak $3+2\sqrt3$,\allowbreak $1+\sqrt3$,\allowbreak $3+5\sqrt3$,\allowbreak $-1+\sqrt3$,\allowbreak $-1+2\sqrt3$)\\[1pt]
35 & (2,\allowbreak 2,\allowbreak 2,\allowbreak 2,\allowbreak 2,\allowbreak 2,\allowbreak 2) & $-3-5\sqrt3$ & $\tfrac{3}{2}$ & ($2$,\allowbreak $3+\sqrt3$,\allowbreak $7-3\sqrt3$,\allowbreak $3+\sqrt3$,\allowbreak $7-3\sqrt3$,\allowbreak $4+2\sqrt3$,\allowbreak $12-2\sqrt3$)\\[1pt]
36$^*$ & (2,\allowbreak 2,\allowbreak 2,\allowbreak 2,\allowbreak 2,\allowbreak 2,\allowbreak 4) & $-9-\sqrt3{}^\ddagger$ & $\tfrac{7}{4}$ & ($-1+\sqrt3$,\allowbreak $-6+8\sqrt3$,\allowbreak $1+\sqrt3$,\allowbreak $2\sqrt3$,\allowbreak $1+3\sqrt3$,\allowbreak $1+\sqrt3$,\allowbreak $1+\sqrt3$)\\[1pt]
37 & (12,\allowbreak 2,\allowbreak 2,\allowbreak 3,\allowbreak 2,\allowbreak 2,\allowbreak 2) & $-11-11\sqrt3$ & $\tfrac{25}{12}$ & ($2$,\allowbreak $4+2\sqrt3$,\allowbreak $44+22\sqrt3$,\allowbreak $2$,\allowbreak $2$,\allowbreak $5-\sqrt3$,\allowbreak $5+\sqrt3$)\\[1pt]
38 & (4,\allowbreak 2,\allowbreak 2,\allowbreak 2,\allowbreak 4,\allowbreak 2,\allowbreak 2,\allowbreak 2) & $4-3\sqrt3{}^\dagger$ & $\tfrac{5}{2}$ & ($2$,\allowbreak $1$,\allowbreak $5-\sqrt3$,\allowbreak $2+\sqrt3$,\allowbreak $2$,\allowbreak $1$,\allowbreak $5-\sqrt3$,\allowbreak $2+\sqrt3$)\\[1pt]
39 & (2,\allowbreak 2,\allowbreak 3,\allowbreak 12,\allowbreak 2,\allowbreak 2,\allowbreak 3,\allowbreak 12) & $-1-5\sqrt3$ & $\tfrac{19}{6}$ & ($2$,\allowbreak $14-4\sqrt3$,\allowbreak $4+2\sqrt3$,\allowbreak $4+2\sqrt3$,\allowbreak $2$,\allowbreak $14-4\sqrt3$,\allowbreak $4+2\sqrt3$,\allowbreak $4+2\sqrt3$)\\[1pt]
40 & (2,\allowbreak 2,\allowbreak 4,\allowbreak 2,\allowbreak 2,\allowbreak 4,\allowbreak 2,\allowbreak 2) & $9-7\sqrt3{}^\dagger$ & $\tfrac{5}{2}$ & ($3-\sqrt3$,\allowbreak $7-3\sqrt3$,\allowbreak $1$,\allowbreak $2$,\allowbreak $3-\sqrt3$,\allowbreak $2+\sqrt3$,\allowbreak $4+2\sqrt3$,\allowbreak $7-3\sqrt3$)\\[1pt]
41 & (4,\allowbreak 2,\allowbreak 2,\allowbreak 2,\allowbreak 2,\allowbreak 4,\allowbreak 2,\allowbreak 2) & $3-5\sqrt3{}^\dagger$ & $\tfrac{5}{2}$ & ($1$,\allowbreak $2$,\allowbreak $3+\sqrt3$,\allowbreak $7+3\sqrt3$,\allowbreak $3+\sqrt3$,\allowbreak $2+\sqrt3$,\allowbreak $4+2\sqrt3$,\allowbreak $7+3\sqrt3$)\\[1pt]
42$^*$ & (2,\allowbreak 2,\allowbreak 2,\allowbreak 2,\allowbreak 2,\allowbreak 2,\allowbreak 2,\allowbreak 2) & $-9-4\sqrt3$ & $2$ & ($-1+2\sqrt3$,\allowbreak $3+2\sqrt3$,\allowbreak $8+6\sqrt3$,\allowbreak $2\sqrt3$,\allowbreak $-1+2\sqrt3$,\allowbreak $3+2\sqrt3$,\allowbreak $8+6\sqrt3$,\allowbreak $2\sqrt3$)\\[1pt]
43 & (12,\allowbreak 2,\allowbreak 2,\allowbreak 3,\allowbreak 12,\allowbreak 2,\allowbreak 2,\allowbreak 3) & $1-5\sqrt3$ & $\tfrac{19}{6}$ & ($2$,\allowbreak $4+2\sqrt3$,\allowbreak $14+4\sqrt3$,\allowbreak $2$,\allowbreak $2$,\allowbreak $4+2\sqrt3$,\allowbreak $14+4\sqrt3$,\allowbreak $2$)\\[1pt]
44$^*$ & (4,\allowbreak 2,\allowbreak 2,\allowbreak 2,\allowbreak 4,\allowbreak 2,\allowbreak 2,\allowbreak 2) & $-7-3\sqrt3{}^\ddagger$ & $\tfrac{5}{2}$ & ($1+\sqrt3$,\allowbreak $-1+\sqrt3$,\allowbreak $-8+6\sqrt3$,\allowbreak $1+\sqrt3$,\allowbreak $1+\sqrt3$,\allowbreak $-1+\sqrt3$,\allowbreak $-8+6\sqrt3$,\allowbreak $1+\sqrt3$)\\[1pt]
45 & (2,\allowbreak 2,\allowbreak 2,\allowbreak 2,\allowbreak 2,\allowbreak 2,\allowbreak 2,\allowbreak 2) & $3-5\sqrt3$ & $2$ & ($2$,\allowbreak $3-\sqrt3$,\allowbreak $5-\sqrt3$,\allowbreak $4+2\sqrt3$,\allowbreak $2$,\allowbreak $3-\sqrt3$,\allowbreak $5-\sqrt3$,\allowbreak $4+2\sqrt3$)\\[1pt]
46$^*$ & (2,\allowbreak 2,\allowbreak 2,\allowbreak 4,\allowbreak 2,\allowbreak 2,\allowbreak 2,\allowbreak 4) & $-7+3\sqrt3{}^\ddagger$ & $\tfrac{5}{2}$ & ($-1+\sqrt3$,\allowbreak $-1+\sqrt3$,\allowbreak $-2+4\sqrt3$,\allowbreak $1+\sqrt3$,\allowbreak $-1+\sqrt3$,\allowbreak $-1+\sqrt3$,\allowbreak $-2+4\sqrt3$,\allowbreak $1+\sqrt3$)\\[1pt]
47$^*$ & (2,\allowbreak 2,\allowbreak 2,\allowbreak 2,\allowbreak 2,\allowbreak 2,\allowbreak 2,\allowbreak 2) & $-7+\sqrt3$ & $2$ & ($-1+\sqrt3$,\allowbreak $-10+8\sqrt3$,\allowbreak $1+\sqrt3$,\allowbreak $4+6\sqrt3$,\allowbreak $-1+\sqrt3$,\allowbreak $-10+8\sqrt3$,\allowbreak $1+\sqrt3$,\allowbreak $4+6\sqrt3$)\\[1pt]
48 & (2,\allowbreak 2,\allowbreak 4,\allowbreak 2,\allowbreak 2,\allowbreak 2,\allowbreak 4,\allowbreak 2) & $1-2\sqrt3{}^\dagger$ & $\tfrac{5}{2}$ & ($5+\sqrt3$,\allowbreak $1$,\allowbreak $4+2\sqrt3$,\allowbreak $2+\sqrt3$,\allowbreak $5+\sqrt3$,\allowbreak $1$,\allowbreak $4+2\sqrt3$,\allowbreak $2+\sqrt3$)\\[1pt]
49 & (2,\allowbreak 2,\allowbreak 2,\allowbreak 2,\allowbreak 2,\allowbreak 2,\allowbreak 2,\allowbreak 2) & $-3-5\sqrt3$ & $2$ & ($2$,\allowbreak $7-3\sqrt3$,\allowbreak $3-\sqrt3$,\allowbreak $4+2\sqrt3$,\allowbreak $2$,\allowbreak $7-3\sqrt3$,\allowbreak $3-\sqrt3$,\allowbreak $4+2\sqrt3$)\\[1pt]
50$^*$ & (3,\allowbreak 2,\allowbreak 2,\allowbreak 2,\allowbreak 3,\allowbreak 2,\allowbreak 2,\allowbreak 2) & $-15+7\sqrt3$ & $\tfrac{7}{3}$ & ($2\sqrt3$,\allowbreak $2\sqrt3$,\allowbreak $1+\sqrt3$,\allowbreak $-7+5\sqrt3$,\allowbreak $2\sqrt3$,\allowbreak $2\sqrt3$,\allowbreak $1+\sqrt3$,\allowbreak $-7+5\sqrt3$)\\[1pt]
51 & (2,\allowbreak 2,\allowbreak 2,\allowbreak 2,\allowbreak 2,\allowbreak 2,\allowbreak 12,\allowbreak 2,\allowbreak 2) & $-27-23\sqrt3$ & $\tfrac{35}{12}$ & ($10-4\sqrt3$,\allowbreak $7-3\sqrt3$,\allowbreak $15+7\sqrt3$,\allowbreak $2$,\allowbreak $23+9\sqrt3$,\allowbreak $3+\sqrt3$,\allowbreak $4+2\sqrt3$,\allowbreak $2$,\allowbreak $12-2\sqrt3$)\\[1pt]
52$^*$ & (2,\allowbreak 2,\allowbreak 4,\allowbreak 2,\allowbreak 2,\allowbreak 2,\allowbreak 2,\allowbreak 2,\allowbreak 2) & $-9-2\sqrt3{}^\ddagger$ & $\tfrac{11}{4}$ & ($\sqrt3$,\allowbreak $2+3\sqrt3$,\allowbreak $-1+\sqrt3$,\allowbreak $1+\sqrt3$,\allowbreak $-5+4\sqrt3$,\allowbreak $6+4\sqrt3$,\allowbreak $-10+8\sqrt3$,\allowbreak $6+4\sqrt3$,\allowbreak $-5+4\sqrt3$)\\[1pt]
53 & (2,\allowbreak 2,\allowbreak 2,\allowbreak 2,\allowbreak 2,\allowbreak 2,\allowbreak 2,\allowbreak 2,\allowbreak 2,\allowbreak 2) & $-4-3\sqrt3$ & $3$ & ($1$,\allowbreak $5+\sqrt3$,\allowbreak $2+\sqrt3$,\allowbreak $4+2\sqrt3$,\allowbreak $2+\sqrt3$,\allowbreak $1$,\allowbreak $5+\sqrt3$,\allowbreak $2+\sqrt3$,\allowbreak $4+2\sqrt3$,\allowbreak $2+\sqrt3$)\\[1pt]
54 & (2,\allowbreak 2,\allowbreak 2,\allowbreak 2,\allowbreak 2,\allowbreak 2,\allowbreak 2,\allowbreak 2,\allowbreak 2,\allowbreak 2) & $-9-7\sqrt3$ & $3$ & ($3-\sqrt3$,\allowbreak $7+3\sqrt3$,\allowbreak $1$,\allowbreak $9-4\sqrt3$,\allowbreak $2+\sqrt3$,\allowbreak $3-\sqrt3$,\allowbreak $7+3\sqrt3$,\allowbreak $4+2\sqrt3$,\allowbreak $12+2\sqrt3$,\allowbreak $2$)\\[1pt]
55 & (2,\allowbreak 2,\allowbreak 2,\allowbreak 2,\allowbreak 2,\allowbreak 2,\allowbreak 2,\allowbreak 2,\allowbreak 2,\allowbreak 2) & $-1-2\sqrt3$ & $3$ & ($1$,\allowbreak $5-\sqrt3$,\allowbreak $2+\sqrt3$,\allowbreak $1$,\allowbreak $2$,\allowbreak $1$,\allowbreak $5-\sqrt3$,\allowbreak $2+\sqrt3$,\allowbreak $1$,\allowbreak $2$)\\[1pt]
56$^*$ & (2,\allowbreak 2,\allowbreak 2,\allowbreak 2,\allowbreak 2,\allowbreak 2,\allowbreak 2,\allowbreak 2,\allowbreak 2,\allowbreak 2) & $-9+\sqrt3$ & $3$ & ($-1+\sqrt3$,\allowbreak $-12+10\sqrt3$,\allowbreak $1+\sqrt3$,\allowbreak $7+5\sqrt3$,\allowbreak $1+\sqrt3$,\allowbreak $3+4\sqrt3$,\allowbreak $-1+\sqrt3$,\allowbreak $6+4\sqrt3$,\allowbreak $7+5\sqrt3$,\allowbreak $\sqrt3$)\\[1pt]
57 & (4,\allowbreak 2,\allowbreak 2,\allowbreak 2,\allowbreak 2,\allowbreak 4,\allowbreak 2,\allowbreak 2,\allowbreak 2,\allowbreak 2) & $6-5\sqrt3{}^\dagger$ & $\tfrac{7}{2}$ & ($2$,\allowbreak $1$,\allowbreak $3+\sqrt3$,\allowbreak $5-2\sqrt3$,\allowbreak $2+\sqrt3$,\allowbreak $2$,\allowbreak $1$,\allowbreak $3+\sqrt3$,\allowbreak $5-2\sqrt3$,\allowbreak $2+\sqrt3$)\\[1pt]
58$^*$ & (2,\allowbreak 2,\allowbreak 2,\allowbreak 2,\allowbreak 2,\allowbreak 2,\allowbreak 2,\allowbreak 2,\allowbreak 2,\allowbreak 2) & $-15+\sqrt3$ & $3$ & ($-1+\sqrt3$,\allowbreak $-18+16\sqrt3$,\allowbreak $1+\sqrt3$,\allowbreak $6+4\sqrt3$,\allowbreak $-1+5\sqrt3$,\allowbreak $-1+\sqrt3$,\allowbreak $-18+16\sqrt3$,\allowbreak $1+\sqrt3$,\allowbreak $6+4\sqrt3$,\allowbreak $-1+5\sqrt3$)\\[1pt]
59 & (2,\allowbreak 2,\allowbreak 2,\allowbreak 2,\allowbreak 2,\allowbreak 2,\allowbreak 2,\allowbreak 2,\allowbreak 2,\allowbreak 2) & $-5\sqrt3$ & $3$ & ($1$,\allowbreak $15-5\sqrt3$,\allowbreak $2+\sqrt3$,\allowbreak $20+10\sqrt3$,\allowbreak $2+\sqrt3$,\allowbreak $5$,\allowbreak $3+\sqrt3$,\allowbreak $10+5\sqrt3$,\allowbreak $4+2\sqrt3$,\allowbreak $10+5\sqrt3$)\\[1pt]
60 & (2,\allowbreak 2,\allowbreak 2,\allowbreak 2,\allowbreak 2,\allowbreak 2,\allowbreak 2,\allowbreak 2,\allowbreak 2,\allowbreak 2) & $3-4\sqrt3$ & $3$ & ($2$,\allowbreak $5+2\sqrt3$,\allowbreak $3-\sqrt3$,\allowbreak $2+\sqrt3$,\allowbreak $5+2\sqrt3$,\allowbreak $2$,\allowbreak $5+2\sqrt3$,\allowbreak $3-\sqrt3$,\allowbreak $2+\sqrt3$,\allowbreak $5+2\sqrt3$)\\[1pt]
61$^*$ & (2,\allowbreak 2,\allowbreak 2,\allowbreak 2,\allowbreak 2,\allowbreak 2,\allowbreak 2,\allowbreak 2,\allowbreak 2,\allowbreak 2) & $-6-\sqrt3$ & $3$ & ($-1+\sqrt3$,\allowbreak $-3+5\sqrt3$,\allowbreak $1+\sqrt3$,\allowbreak $1+2\sqrt3$,\allowbreak $3+2\sqrt3$,\allowbreak $-1+\sqrt3$,\allowbreak $-3+5\sqrt3$,\allowbreak $1+\sqrt3$,\allowbreak $1+2\sqrt3$,\allowbreak $3+2\sqrt3$)\\[1pt]
62 & (2,\allowbreak 2,\allowbreak 2,\allowbreak 2,\allowbreak 2,\allowbreak 2,\allowbreak 2,\allowbreak 2,\allowbreak 2,\allowbreak 2) & $3-5\sqrt3$ & $3$ & ($3+\sqrt3$,\allowbreak $5-\sqrt3$,\allowbreak $2$,\allowbreak $18-8\sqrt3$,\allowbreak $4+2\sqrt3$,\allowbreak $3+\sqrt3$,\allowbreak $5-\sqrt3$,\allowbreak $2$,\allowbreak $18-8\sqrt3$,\allowbreak $4+2\sqrt3$)\\[1pt]
63 & (2,\allowbreak 2,\allowbreak 2,\allowbreak 2,\allowbreak 12,\allowbreak 2,\allowbreak 2,\allowbreak 2,\allowbreak 2,\allowbreak 12) & $-15-13\sqrt3$ & $\tfrac{23}{6}$ & ($2$,\allowbreak $11-3\sqrt3$,\allowbreak $3-\sqrt3$,\allowbreak $13+5\sqrt3$,\allowbreak $4+2\sqrt3$,\allowbreak $2$,\allowbreak $11-3\sqrt3$,\allowbreak $3-\sqrt3$,\allowbreak $13+5\sqrt3$,\allowbreak $4+2\sqrt3$)\\[1pt]
64$^*$ & (4,\allowbreak 2,\allowbreak 2,\allowbreak 2,\allowbreak 2,\allowbreak 4,\allowbreak 2,\allowbreak 2,\allowbreak 2,\allowbreak 2) & $-15-7\sqrt3{}^\ddagger$ & $\tfrac{7}{2}$ & ($1+\sqrt3$,\allowbreak $-1+\sqrt3$,\allowbreak $2\sqrt3$,\allowbreak $7+5\sqrt3$,\allowbreak $1+\sqrt3$,\allowbreak $1+\sqrt3$,\allowbreak $-1+\sqrt3$,\allowbreak $2\sqrt3$,\allowbreak $7+5\sqrt3$,\allowbreak $1+\sqrt3$)\\[1pt]
65$^*$ & (3,\allowbreak 2,\allowbreak 2,\allowbreak 2,\allowbreak 2,\allowbreak 3,\allowbreak 2,\allowbreak 2,\allowbreak 2,\allowbreak 2) & $-9+4\sqrt3$ & $\tfrac{10}{3}$ & ($2\sqrt3$,\allowbreak $2\sqrt3$,\allowbreak $-8+6\sqrt3$,\allowbreak $3+2\sqrt3$,\allowbreak $1+2\sqrt3$,\allowbreak $2\sqrt3$,\allowbreak $2\sqrt3$,\allowbreak $-8+6\sqrt3$,\allowbreak $3+2\sqrt3$,\allowbreak $1+2\sqrt3$)\\[1pt]
66$^*$ & (2,\allowbreak 2,\allowbreak 2,\allowbreak 2,\allowbreak 2,\allowbreak 2,\allowbreak 2,\allowbreak 2,\allowbreak 2,\allowbreak 2,\allowbreak 2) & $-9-\sqrt3$ & $\tfrac{7}{2}$ & ($-1+\sqrt3$,\allowbreak $-6+8\sqrt3$,\allowbreak $1+\sqrt3$,\allowbreak $3+2\sqrt3$,\allowbreak $1+3\sqrt3$,\allowbreak $1+\sqrt3$,\allowbreak $1+3\sqrt3$,\allowbreak $2\sqrt3$,\allowbreak $1+\sqrt3$,\allowbreak $6+5\sqrt3$,\allowbreak $-1+\sqrt3$)\\[1pt]
67 & (2,\allowbreak 2,\allowbreak 2,\allowbreak 2,\allowbreak 2,\allowbreak 2,\allowbreak 2,\allowbreak 2,\allowbreak 2,\allowbreak 2,\allowbreak 2,\allowbreak 2) & $-3-4\sqrt3$ & $4$ & ($2$,\allowbreak $1$,\allowbreak $8+2\sqrt3$,\allowbreak $4+2\sqrt3$,\allowbreak $5-2\sqrt3$,\allowbreak $1$,\allowbreak $2$,\allowbreak $1$,\allowbreak $8+2\sqrt3$,\allowbreak $4+2\sqrt3$,\allowbreak $5-2\sqrt3$,\allowbreak $1$)\\[1pt]
68 & (2,\allowbreak 2,\allowbreak 2,\allowbreak 2,\allowbreak 2,\allowbreak 2,\allowbreak 2,\allowbreak 2,\allowbreak 2,\allowbreak 2,\allowbreak 2,\allowbreak 2) & $-3-7\sqrt3$ & $4$ & ($2$,\allowbreak $7+\sqrt3$,\allowbreak $3+\sqrt3$,\allowbreak $4+2\sqrt3$,\allowbreak $11-5\sqrt3$,\allowbreak $3+\sqrt3$,\allowbreak $2$,\allowbreak $7+\sqrt3$,\allowbreak $3+\sqrt3$,\allowbreak $4+2\sqrt3$,\allowbreak $11-5\sqrt3$,\allowbreak $3+\sqrt3$)\\[1pt]
69 & (2,\allowbreak 2,\allowbreak 2,\allowbreak 2,\allowbreak 2,\allowbreak 2,\allowbreak 2,\allowbreak 2,\allowbreak 2,\allowbreak 2,\allowbreak 2,\allowbreak 2) & $-6-5\sqrt3$ & $4$ & ($2$,\allowbreak $10+4\sqrt3$,\allowbreak $2+\sqrt3$,\allowbreak $4+2\sqrt3$,\allowbreak $2+\sqrt3$,\allowbreak $4-\sqrt3$,\allowbreak $2$,\allowbreak $10+4\sqrt3$,\allowbreak $2+\sqrt3$,\allowbreak $4+2\sqrt3$,\allowbreak $2+\sqrt3$,\allowbreak $4-\sqrt3$)\\[1pt]
70 & (2,\allowbreak 2,\allowbreak 12,\allowbreak 2,\allowbreak 2,\allowbreak 2,\allowbreak 2,\allowbreak 2,\allowbreak 12,\allowbreak 2,\allowbreak 2,\allowbreak 2) & $3-11\sqrt3$ & $\tfrac{29}{6}$ & ($2$,\allowbreak $36-14\sqrt3$,\allowbreak $4+2\sqrt3$,\allowbreak $2$,\allowbreak $11-\sqrt3$,\allowbreak $3+\sqrt3$,\allowbreak $2$,\allowbreak $36-14\sqrt3$,\allowbreak $4+2\sqrt3$,\allowbreak $2$,\allowbreak $11-\sqrt3$,\allowbreak $3+\sqrt3$)\\[1pt]
71 & (12,\allowbreak 2,\allowbreak 2,\allowbreak 2,\allowbreak 2,\allowbreak 2,\allowbreak 12,\allowbreak 2,\allowbreak 2,\allowbreak 2,\allowbreak 2,\allowbreak 2) & $-3-11\sqrt3$ & $\tfrac{29}{6}$ & ($2$,\allowbreak $4+2\sqrt3$,\allowbreak $3+\sqrt3$,\allowbreak $19-9\sqrt3$,\allowbreak $4+2\sqrt3$,\allowbreak $30-8\sqrt3$,\allowbreak $2$,\allowbreak $4+2\sqrt3$,\allowbreak $3+\sqrt3$,\allowbreak $19-9\sqrt3$,\allowbreak $4+2\sqrt3$,\allowbreak $30-8\sqrt3$)\\[1pt]
72$^*$ & (2,\allowbreak 2,\allowbreak 2,\allowbreak 2,\allowbreak 2,\allowbreak 2,\allowbreak 2,\allowbreak 2,\allowbreak 2,\allowbreak 2,\allowbreak 2,\allowbreak 2) & $-9+2\sqrt3$ & $4$ & ($2\sqrt3$,\allowbreak $-4+6\sqrt3$,\allowbreak $3+2\sqrt3$,\allowbreak $10+8\sqrt3$,\allowbreak $3+2\sqrt3$,\allowbreak $5+4\sqrt3$,\allowbreak $2\sqrt3$,\allowbreak $-4+6\sqrt3$,\allowbreak $3+2\sqrt3$,\allowbreak $10+8\sqrt3$,\allowbreak $3+2\sqrt3$,\allowbreak $5+4\sqrt3$)\\[1pt]
73 & (2,\allowbreak 2,\allowbreak 2,\allowbreak 2,\allowbreak 4,\allowbreak 2,\allowbreak 2,\allowbreak 2,\allowbreak 2,\allowbreak 2,\allowbreak 2,\allowbreak 4,\allowbreak 2,\allowbreak 2) & $2-3\sqrt3{}^\dagger$ & $\tfrac{11}{2}$ & ($1$,\allowbreak $11-5\sqrt3$,\allowbreak $2+\sqrt3$,\allowbreak $7+\sqrt3$,\allowbreak $1$,\allowbreak $2$,\allowbreak $2+\sqrt3$,\allowbreak $1$,\allowbreak $11-5\sqrt3$,\allowbreak $2+\sqrt3$,\allowbreak $7+\sqrt3$,\allowbreak $1$,\allowbreak $2$,\allowbreak $2+\sqrt3$)\\[1pt]
74 & (2,\allowbreak 2,\allowbreak 12,\allowbreak 4,\allowbreak 2,\allowbreak 2,\allowbreak 2,\allowbreak 2,\allowbreak 2,\allowbreak 12,\allowbreak 4,\allowbreak 2,\allowbreak 2,\allowbreak 2) & $-9-8\sqrt3{}^\dagger$ & $\tfrac{19}{3}$ & ($1$,\allowbreak $16+6\sqrt3$,\allowbreak $4+2\sqrt3$,\allowbreak $2$,\allowbreak $1$,\allowbreak $7-2\sqrt3$,\allowbreak $4+2\sqrt3$,\allowbreak $1$,\allowbreak $16+6\sqrt3$,\allowbreak $4+2\sqrt3$,\allowbreak $2$,\allowbreak $1$,\allowbreak $7-2\sqrt3$,\allowbreak $4+2\sqrt3$)\\[1pt]
75$^*$ & (2,\allowbreak 2,\allowbreak 2,\allowbreak 2,\allowbreak 2,\allowbreak 2,\allowbreak 2,\allowbreak 2,\allowbreak 2,\allowbreak 2,\allowbreak 2,\allowbreak 2,\allowbreak 2,\allowbreak 2) & $-6-\sqrt3$ & $5$ & ($-1+\sqrt3$,\allowbreak $\sqrt3$,\allowbreak $2+4\sqrt3$,\allowbreak $6+4\sqrt3$,\allowbreak $-4+3\sqrt3$,\allowbreak $1+\sqrt3$,\allowbreak $9+7\sqrt3$,\allowbreak $-1+\sqrt3$,\allowbreak $\sqrt3$,\allowbreak $2+4\sqrt3$,\allowbreak $6+4\sqrt3$,\allowbreak $-4+3\sqrt3$,\allowbreak $1+\sqrt3$,\allowbreak $9+7\sqrt3$)\\[1pt]
76$^*$ & (2,\allowbreak 2,\allowbreak 2,\allowbreak 2,\allowbreak 4,\allowbreak 2,\allowbreak 2,\allowbreak 2,\allowbreak 2,\allowbreak 2,\allowbreak 2,\allowbreak 4,\allowbreak 2,\allowbreak 2) & $-11+5\sqrt3{}^\ddagger$ & $\tfrac{11}{2}$ & ($-1+\sqrt3$,\allowbreak $10+8\sqrt3$,\allowbreak $1+\sqrt3$,\allowbreak $-4+6\sqrt3$,\allowbreak $-1+\sqrt3$,\allowbreak $1+\sqrt3$,\allowbreak $1+\sqrt3$,\allowbreak $-1+\sqrt3$,\allowbreak $10+8\sqrt3$,\allowbreak $1+\sqrt3$,\allowbreak $-4+6\sqrt3$,\allowbreak $-1+\sqrt3$,\allowbreak $1+\sqrt3$,\allowbreak $1+\sqrt3$)\\[1pt]
77 & (2,\allowbreak 2,\allowbreak 2,\allowbreak 2,\allowbreak 2,\allowbreak 2,\allowbreak 2,\allowbreak 2,\allowbreak 2,\allowbreak 2,\allowbreak 2,\allowbreak 2,\allowbreak 2,\allowbreak 2) & $3-5\sqrt3$ & $5$ & ($3-\sqrt3$,\allowbreak $7+3\sqrt3$,\allowbreak $2$,\allowbreak $12+2\sqrt3$,\allowbreak $4+2\sqrt3$,\allowbreak $3-\sqrt3$,\allowbreak $7+3\sqrt3$,\allowbreak $3-\sqrt3$,\allowbreak $7+3\sqrt3$,\allowbreak $2$,\allowbreak $12+2\sqrt3$,\allowbreak $4+2\sqrt3$,\allowbreak $3-\sqrt3$,\allowbreak $7+3\sqrt3$)\\[1pt]
78$^*$ & (2,\allowbreak 2,\allowbreak 2,\allowbreak 2,\allowbreak 2,\allowbreak 2,\allowbreak 2,\allowbreak 2,\allowbreak 2,\allowbreak 2,\allowbreak 2,\allowbreak 2,\allowbreak 2,\allowbreak 2) & $-33+11\sqrt3$ & $5$ & ($-1+\sqrt3$,\allowbreak $-3+5\sqrt3$,\allowbreak $-2+4\sqrt3$,\allowbreak $-8+6\sqrt3$,\allowbreak $1+\sqrt3$,\allowbreak $-11+11\sqrt3$,\allowbreak $2\sqrt3$,\allowbreak $-1+\sqrt3$,\allowbreak $-3+5\sqrt3$,\allowbreak $-2+4\sqrt3$,\allowbreak $-8+6\sqrt3$,\allowbreak $1+\sqrt3$,\allowbreak $-11+11\sqrt3$,\allowbreak $2\sqrt3$)\\[1pt]
79 & (2,\allowbreak 2,\allowbreak 2,\allowbreak 2,\allowbreak 2,\allowbreak 4,\allowbreak 12,\allowbreak 2,\allowbreak 2,\allowbreak 2,\allowbreak 2,\allowbreak 2,\allowbreak 4,\allowbreak 12) & $-6-7\sqrt3{}^\dagger$ & $\tfrac{19}{3}$ & ($2$,\allowbreak $14+4\sqrt3$,\allowbreak $2+\sqrt3$,\allowbreak $2$,\allowbreak $8-3\sqrt3$,\allowbreak $2+\sqrt3$,\allowbreak $4+2\sqrt3$,\allowbreak $2$,\allowbreak $14+4\sqrt3$,\allowbreak $2+\sqrt3$,\allowbreak $2$,\allowbreak $8-3\sqrt3$,\allowbreak $2+\sqrt3$,\allowbreak $4+2\sqrt3$)\\[1pt]
80$^*$ & (2,\allowbreak 2,\allowbreak 2,\allowbreak 2,\allowbreak 2,\allowbreak 2,\allowbreak 2,\allowbreak 2,\allowbreak 2,\allowbreak 2,\allowbreak 2,\allowbreak 2,\allowbreak 2,\allowbreak 2) & $-33+11\sqrt3$ & $5$ & ($2+4\sqrt3$,\allowbreak $3+5\sqrt3$,\allowbreak $1+\sqrt3$,\allowbreak $2\sqrt3$,\allowbreak $11+11\sqrt3$,\allowbreak $-1+\sqrt3$,\allowbreak $8+6\sqrt3$,\allowbreak $2+4\sqrt3$,\allowbreak $3+5\sqrt3$,\allowbreak $1+\sqrt3$,\allowbreak $2\sqrt3$,\allowbreak $11+11\sqrt3$,\allowbreak $-1+\sqrt3$,\allowbreak $8+6\sqrt3$)\\[1pt]
81 & (2,\allowbreak 2,\allowbreak 2,\allowbreak 2,\allowbreak 2,\allowbreak 2,\allowbreak 2,\allowbreak 2,\allowbreak 2,\allowbreak 2,\allowbreak 2,\allowbreak 2,\allowbreak 2,\allowbreak 2,\allowbreak 2,\allowbreak 2) & $-6-5\sqrt3$ & $6$ & ($2$,\allowbreak $10+4\sqrt3$,\allowbreak $2+\sqrt3$,\allowbreak $1$,\allowbreak $15-7\sqrt3$,\allowbreak $2+\sqrt3$,\allowbreak $3-\sqrt3$,\allowbreak $4-\sqrt3$,\allowbreak $2$,\allowbreak $10+4\sqrt3$,\allowbreak $2+\sqrt3$,\allowbreak $1$,\allowbreak $15-7\sqrt3$,\allowbreak $2+\sqrt3$,\allowbreak $3-\sqrt3$,\allowbreak $4-\sqrt3$)\\[1pt]
82 & (2,\allowbreak 2,\allowbreak 2,\allowbreak 2,\allowbreak 2,\allowbreak 2,\allowbreak 2,\allowbreak 2,\allowbreak 2,\allowbreak 2,\allowbreak 2,\allowbreak 2,\allowbreak 2,\allowbreak 2,\allowbreak 2,\allowbreak 2) & $-3-5\sqrt3$ & $6$ & ($1$,\allowbreak $7-3\sqrt3$,\allowbreak $4+2\sqrt3$,\allowbreak $12-2\sqrt3$,\allowbreak $2$,\allowbreak $3+\sqrt3$,\allowbreak $2+\sqrt3$,\allowbreak $9+4\sqrt3$,\allowbreak $1$,\allowbreak $7-3\sqrt3$,\allowbreak $4+2\sqrt3$,\allowbreak $12-2\sqrt3$,\allowbreak $2$,\allowbreak $3+\sqrt3$,\allowbreak $2+\sqrt3$,\allowbreak $9+4\sqrt3$)\\[1pt]
83 & (2,\allowbreak 2,\allowbreak 2,\allowbreak 2,\allowbreak 2,\allowbreak 2,\allowbreak 2,\allowbreak 2,\allowbreak 2,\allowbreak 2,\allowbreak 2,\allowbreak 2,\allowbreak 2,\allowbreak 2,\allowbreak 2,\allowbreak 2) & $15-11\sqrt3$ & $6$ & ($3+\sqrt3$,\allowbreak $7+\sqrt3$,\allowbreak $3+\sqrt3$,\allowbreak $11-5\sqrt3$,\allowbreak $2$,\allowbreak $3+\sqrt3$,\allowbreak $4+2\sqrt3$,\allowbreak $7+\sqrt3$,\allowbreak $3+\sqrt3$,\allowbreak $7+\sqrt3$,\allowbreak $3+\sqrt3$,\allowbreak $11-5\sqrt3$,\allowbreak $2$,\allowbreak $3+\sqrt3$,\allowbreak $4+2\sqrt3$,\allowbreak $7+\sqrt3$)\\[1pt]
84$^*$ & (2,\allowbreak 2,\allowbreak 2,\allowbreak 2,\allowbreak 2,\allowbreak 2,\allowbreak 2,\allowbreak 2,\allowbreak 2,\allowbreak 2,\allowbreak 2,\allowbreak 2,\allowbreak 2,\allowbreak 2,\allowbreak 2,\allowbreak 2) & $-12-5\sqrt3$ & $6$ & ($-1+\sqrt3$,\allowbreak $5+4\sqrt3$,\allowbreak $\sqrt3$,\allowbreak $10+8\sqrt3$,\allowbreak $6+4\sqrt3$,\allowbreak $-2+3\sqrt3$,\allowbreak $1+\sqrt3$,\allowbreak $\sqrt3$,\allowbreak $-1+\sqrt3$,\allowbreak $5+4\sqrt3$,\allowbreak $\sqrt3$,\allowbreak $10+8\sqrt3$,\allowbreak $6+4\sqrt3$,\allowbreak $-2+3\sqrt3$,\allowbreak $1+\sqrt3$,\allowbreak $\sqrt3$)\\[1pt]
85$^*$ & (2,\allowbreak 2,\allowbreak 2,\allowbreak 2,\allowbreak 2,\allowbreak 2,\allowbreak 2,\allowbreak 2,\allowbreak 2,\allowbreak 2,\allowbreak 2,\allowbreak 2,\allowbreak 2,\allowbreak 2,\allowbreak 2,\allowbreak 2) & $-15+7\sqrt3$ & $6$ & ($1+\sqrt3$,\allowbreak $-1+\sqrt3$,\allowbreak $1+3\sqrt3$,\allowbreak $-1+\sqrt3$,\allowbreak $1+3\sqrt3$,\allowbreak $2\sqrt3$,\allowbreak $-1+\sqrt3$,\allowbreak $-6+8\sqrt3$,\allowbreak $1+\sqrt3$,\allowbreak $-1+\sqrt3$,\allowbreak $1+3\sqrt3$,\allowbreak $-1+\sqrt3$,\allowbreak $1+3\sqrt3$,\allowbreak $2\sqrt3$,\allowbreak $-1+\sqrt3$,\allowbreak $-6+8\sqrt3$)\\[1pt]
86 & (2,\allowbreak 2,\allowbreak 2,\allowbreak 2,\allowbreak 2,\allowbreak 2,\allowbreak 2,\allowbreak 2,\allowbreak 2,\allowbreak 2,\allowbreak 2,\allowbreak 2,\allowbreak 2,\allowbreak 2,\allowbreak 2,\allowbreak 2) & $-27-23\sqrt3$ & $6$ & ($8+2\sqrt3$,\allowbreak $5+\sqrt3$,\allowbreak $2$,\allowbreak $3+\sqrt3$,\allowbreak $19-5\sqrt3$,\allowbreak $4+2\sqrt3$,\allowbreak $42+4\sqrt3$,\allowbreak $2$,\allowbreak $8+2\sqrt3$,\allowbreak $5+\sqrt3$,\allowbreak $2$,\allowbreak $3+\sqrt3$,\allowbreak $19-5\sqrt3$,\allowbreak $4+2\sqrt3$,\allowbreak $42+4\sqrt3$,\allowbreak $2$)\\[1pt]
87 & (2,\allowbreak 2,\allowbreak 2,\allowbreak 2,\allowbreak 2,\allowbreak 2,\allowbreak 2,\allowbreak 2,\allowbreak 2,\allowbreak 2,\allowbreak 2,\allowbreak 2,\allowbreak 2,\allowbreak 2,\allowbreak 2,\allowbreak 2) & $-45-31\sqrt3$ & $6$ & ($2$,\allowbreak $17-\sqrt3$,\allowbreak $3-\sqrt3$,\allowbreak $10+4\sqrt3$,\allowbreak $18+8\sqrt3$,\allowbreak $4+2\sqrt3$,\allowbreak $15-7\sqrt3$,\allowbreak $5+\sqrt3$,\allowbreak $2$,\allowbreak $17-\sqrt3$,\allowbreak $3-\sqrt3$,\allowbreak $10+4\sqrt3$,\allowbreak $18+8\sqrt3$,\allowbreak $4+2\sqrt3$,\allowbreak $15-7\sqrt3$,\allowbreak $5+\sqrt3$)\\[1pt]
88 & (2,\allowbreak 2,\allowbreak 4,\allowbreak 2,\allowbreak 2,\allowbreak 12,\allowbreak 2,\allowbreak 2,\allowbreak 2,\allowbreak 2,\allowbreak 2,\allowbreak 4,\allowbreak 2,\allowbreak 2,\allowbreak 12,\allowbreak 2,\allowbreak 2,\allowbreak 2) & $-7\sqrt3{}^\dagger$ & $\tfrac{25}{3}$ & ($2$,\allowbreak $14$,\allowbreak $2+\sqrt3$,\allowbreak $4+2\sqrt3$,\allowbreak $28+14\sqrt3$,\allowbreak $4+2\sqrt3$,\allowbreak $2$,\allowbreak $2+\sqrt3$,\allowbreak $14+7\sqrt3$,\allowbreak $2$,\allowbreak $14$,\allowbreak $2+\sqrt3$,\allowbreak $4+2\sqrt3$,\allowbreak $28+14\sqrt3$,\allowbreak $4+2\sqrt3$,\allowbreak $2$,\allowbreak $2+\sqrt3$,\allowbreak $14+7\sqrt3$)\\[1pt]
89 & (12,\allowbreak 2,\allowbreak 2,\allowbreak 2,\allowbreak 2,\allowbreak 2,\allowbreak 3,\allowbreak 2,\allowbreak 2,\allowbreak 2,\allowbreak 12,\allowbreak 2,\allowbreak 2,\allowbreak 2,\allowbreak 2,\allowbreak 2,\allowbreak 3,\allowbreak 2,\allowbreak 2,\allowbreak 2) & $19-17\sqrt3$ & $\tfrac{55}{6}$ & ($2$,\allowbreak $4+2\sqrt3$,\allowbreak $5-\sqrt3$,\allowbreak $7+\sqrt3$,\allowbreak $4+2\sqrt3$,\allowbreak $32-2\sqrt3$,\allowbreak $2$,\allowbreak $2$,\allowbreak $11-5\sqrt3$,\allowbreak $5-\sqrt3$,\allowbreak $2$,\allowbreak $4+2\sqrt3$,\allowbreak $5-\sqrt3$,\allowbreak $7+\sqrt3$,\allowbreak $4+2\sqrt3$,\allowbreak $32-2\sqrt3$,\allowbreak $2$,\allowbreak $2$,\allowbreak $11-5\sqrt3$,\allowbreak $5-\sqrt3$)\\[1pt]
\bottomrule
\end{longtable}
 }

\section{Code and data}\label{sec:code}
The code and data are described in \cite[\S A.7]{McLeodGeneral}. Over $\ZZ[\sqrt3]$ the
relevant parts are: the field profile and the normalisations without \hNeg{}
(\texttt{zphi/fields.py}, \texttt{zphi/ring.py}); the results
(\texttt{data/zsqrt3\_rank3.json}) and the classes (\texttt{data/cand\_classes\_3.json});
the full list with Gram matrices (\texttt{data/supplement/zsqrt3\_classes.tex}); the
triangle, diagonal, $\pi/4$-corner and AlVin checks (\texttt{data/triangles\_3.json},
\texttt{data/diagonal\_3.json}, \texttt{data/b2\_3.json},
\texttt{data/alvin\_crosscheck\_3.json}); the independent re-check
(\texttt{tools/indep/}, \texttt{data/indep/}); and the Lean ring \texttt{Ring/ZSqrt3.lean},
certificates \texttt{Data/Cert3/} and identifications \texttt{Data/Iso3\_*.lean}. The
implementation details moved out of this paper (where each change is implemented, the cost
of the certificates, the Birkhoff test statistics, the changes to the certificate generator)
are in the repository README. Code and data are in the repository
\url{https://github.com/johnamcleod/reflective-lattices-real-quadratic}, commit
\texttt{056f6c7}.
 
\section*{Acknowledgements}
The programs, the Lean development and drafts of this text were written with the help
of Claude (Anthropic), an AI assistant, working under the author's direction. The author
is responsible for the content.
\bibliographystyle{amsplain}
\providecommand{\bysame}{\leavevmode\hbox to3em{\hrulefill}\thinspace}
\providecommand{\MR}{\relax\ifhmode\unskip\space\fi MR }
\providecommand{\MRhref}[2]{%
  \href{http://www.ams.org/mathscinet-getitem?mr=#1}{#2}
}
\providecommand{\href}[2]{#2}

\end{document}